\documentclass[pdflatex,sn-mathphys-num]{sn-jnl}% Math and Physical Sciences Numbered Reference Style
\usepackage{graphicx}%
\usepackage{multirow}%
\usepackage{booktabs}%
\usepackage{amsmath,amssymb,amsfonts}%
\usepackage{amsthm}%
\usepackage{mathrsfs}%
\usepackage[title]{appendix}%
\usepackage[table,dvipsnames]{xcolor}%
\usepackage{textcomp}%
\usepackage{manyfoot}%
\usepackage{booktabs}%
\usepackage{algorithm}%
\usepackage{algorithmicx}%
\usepackage[noend]{algpseudocode}%
\usepackage{listings}%
\usepackage{subcaption}
\usepackage{mathtools}
\usepackage{empheq}
\usepackage[T1]{fontenc}
\usepackage{dirtytalk}
\usepackage{rotating}

\usepackage[many]{tcolorbox}
\definecolor{main}{HTML}{BCBCBC}    % setting main color to be used
\definecolor{sub}{HTML}{EEEEEE}     % setting sub color to be used
\tcbset{
    sharp corners,
    colback = white,
    before skip = 0.2cm,    % add extra space before the box
    after skip = 0.5cm      % add extra space after the box
}  
\newtcolorbox{NBbox}{
    colback = sub, 
    colframe = main, 
    boxrule = 0pt, 
    leftrule = 6pt % left rule weight
}

\usepackage{etoolbox}
\usepackage{tikz}
\usetikzlibrary{tikzmark}
\usetikzlibrary{calc}

\usepackage{hyperref}
\usepackage{cleveref}   % load after hyperref
\usetikzlibrary{positioning, arrows.meta}

\errorcontextlines\maxdimen

\newcommand{\ALGtikzmarkcolor}{black}% customise this, if you want
\newcommand{\ALGtikzmarkextraindent}{4pt}% customise this, if you want
\newcommand{\ALGtikzmarkverticaloffsetstart}{-.5ex}% customise this, if you want
\newcommand{\ALGtikzmarkverticaloffsetend}{-.5ex}% customise this, if you want
\makeatletter
\newcounter{ALG@tikzmark@tempcnta}

\newcommand\ALG@tikzmark@start{%
    \global\let\ALG@tikzmark@last\ALG@tikzmark@starttext%
    \expandafter\edef\csname ALG@tikzmark@\theALG@nested\endcsname{\theALG@tikzmark@tempcnta}%
    \tikzmark{ALG@tikzmark@start@\csname ALG@tikzmark@\theALG@nested\endcsname}%
    \addtocounter{ALG@tikzmark@tempcnta}{1}%
}

\def\ALG@tikzmark@starttext{start}
\newcommand\ALG@tikzmark@end{%
    \ifx\ALG@tikzmark@last\ALG@tikzmark@starttext
    \else
        \tikzmark{ALG@tikzmark@end@\csname ALG@tikzmark@\theALG@nested\endcsname}%
        \tikz[overlay,remember picture] \draw[\ALGtikzmarkcolor] let \p{S}=($(pic cs:ALG@tikzmark@start@\csname ALG@tikzmark@\theALG@nested\endcsname)+(\ALGtikzmarkextraindent,\ALGtikzmarkverticaloffsetstart)$), \p{E}=($(pic cs:ALG@tikzmark@end@\csname ALG@tikzmark@\theALG@nested\endcsname)+(\ALGtikzmarkextraindent,\ALGtikzmarkverticaloffsetend)$) in (\x{S},\y{S})--(\x{S},\y{E});%
    \fi
    \gdef\ALG@tikzmark@last{end}%
}

\apptocmd{\ALG@beginblock}{\ALG@tikzmark@start}{}{\errmessage{failed to patch}}
\pretocmd{\ALG@endblock}{\ALG@tikzmark@end}{}{\errmessage{failed to patch}}
\makeatother
\newcommand{\minimize}{\operatornamewithlimits{minimize}}
\newcommand{\post}{\operatorname{post}}
\newcommand{\prior}{\operatorname{pr}}

\theoremstyle{thmstyleone}%
\theoremstyle{thmstyletwo}%

\theoremstyle{thmstylethree}%

\usepackage{enumitem} 
\usepackage[normalem]{ulem} 

\begin{document}

\title[]{Optimal experimental design of a sensor path through a graph}

\author*[1]{\fnm{Marco} \sur{Mangano}}\email{mmangano@anl.gov}

\author[1,2]{\fnm{Samuel} \sur{Filgueira da Silva}}\email{filgueiradasilva.1@osu.edu}

\author[1]{\fnm{Sven} \sur{Leyffer} \email{leyffer@anl.gov}}

\author[1]{\fnm{Rebecca} \sur{Durst} \email{rdurst@anl.gov}}

\author[1]{\fnm{Carlo} \sur{Graziani} \email{cgraziani@anl.gov}}

\author[3]{\fnm{Paul} \sur{Manns} \email{paul.manns@tu-dortmund.de}}

\affil*[1]{\orgdiv{Mathematics and Computer Science Division}, \orgname{Argonne National Laboratory}, \orgaddress{\city{Lemont}, \state{IL}, \country{USA}}}

\affil[2]{\orgdiv{Mechanical and Aerospace Engineering}, \orgname{The Ohio State University}, \orgaddress{\city{Columbus}, \state{OH}, \country{USA}}}

\affil[3]{\orgdiv{Department of Mathematics}, \orgname{TU Dortmund}, \orgaddress{\city{Dortmund}, \country{Germany}}}

% \affil[3]{\orgdiv{Department}, \orgname{Organization}, \orgaddress{\street{Street}, \city{City}, \postcode{610101}, \state{State}, \country{Country}}}

\abstract{Mobile sensors enable the collection of data over large and complex domains, but their trajectories must be designed carefully to make the most of a limited measurement budget. We consider the optimal experimental design (OED) of a sensor path for linear Bayesian inverse problems governed by steady-state partial differential equations, where the sensor is restricted to move along the edges of a graph embedded in the physical domain. We show that the Fisher information matrix of a path decomposes into edge-wise contributions that can be precomputed, so that the posterior precision is affine in the edge-selection variables. Based on this decomposition, we formulate the graph-based path OED problem both as a combinatorial path search and as an equivalent mixed-integer nonlinear program for A-, D-, and a modified E-optimality criteria, and we propose reformulations that replace the matrix factorizations in the objective with explicit bilinear constraints. To compute globally optimal paths, we develop GraphOPT, a parallel enumerative algorithm that is accelerated by a Dijkstra-based length pruning and a sub-enumeration routine, reducing the computational cost by more than two orders of magnitude compared with a naive enumeration. We compare GraphOPT with the MINLP solvers Minotaur, Bonmin, and Gurobi on an advection-diffusion benchmark. GraphOPT is robust with respect to the number of inferred parameters and to nonconvex objectives, whereas the MINLP solvers scale better with the length budget of the path.}



\maketitle

\section{Introduction}
\label{sec:intro}

Computer-based simulations commonly model complex physical systems described by \textit{parametrized} partial differential equations (PDEs) that depend on a set of parameters of interest, such as a forcing term or a boundary value. When these parameters are unknown, real-world data is used to infer them through the solution of an inverse problem. This naturally leads to the question of how to best gather this data. Optimal experimental design (OED) provides a rigorous approach to choose the most informative measurements for efficient data assimilation, guiding the placement of sensors and measurements to minimize uncertainty in model parameter reconstruction~\cite{alexanderian2021optimal,attia2025robust,attia2022optimal}.

When the data needed to reconstruct a set of unknown parameters covers a large domain, mobile sensors become an appealing option. Indeed, technological advancements in mobile manned and unmanned sensing platforms (such as unmanned aerial vehicles, autonomous ground robots, and planetary rovers) have made practical data collection over
large, complex environments possible for a range of applications, including environmental monitoring \cite{hitz2017adaptive}, wildfire surveillance \cite{xu2022uav}, terrain mapping \cite{popovic2020informative}, and search and rescue \cite{meera2019obstacle}. Consequently, these developments have generated interest in trajectory-based OED strategies that maximize the information gain for each measurement while also satisfying path constraints imposed by the domain and sensor limitations. 

Conventional trajectory-based OED methods optimize the sensor path directly, often using nonlinear optimization solvers and discretizing a parametrized continuous path~\cite{aretz2025optimal,neuberger2026path}. Unfortunately, many methods incorporate the sensing platform dynamics and domain obstacles directly as linear and nonlinear optimization constraints. This results in highly nonlinear and nonconvex design spaces, leading to costly optimizations without a guarantee of global optimality. 
Our work addresses this concern by combining OED for linear inverse problems and graph-based path optimization, also known as informative path planning (IPP)~\cite{ott2023sequential}. We formulate a graph-based OED problem in which each edge represents a sensing segment and contributes an edge-level Fisher information matrix computed from measurements along that segment, resulting in a posterior precision that is affine in the edge-selection variables. This formulation allows us to identify globally optimal paths using either enumerative approaches, for which we develop a novel algorithm tailored to path OED, or mixed-integer programming (MIP) solvers. We discuss the optimization formulation for the two approaches in detail and perform a set of numerical experiments to assess their respective advantages and disadvantages.

\subsection{Previous Relevant Work}

In the OED setting, continuous optimal-control and nonlinear-programming formulations have optimized Fisher-information or posterior-uncertainty criteria for distributed-parameter systems~\cite{tricaud2008d,zieba2008mobile}, informative forecasting~\cite{choi2010continuous}, active mapping~\cite{asgharivaskasi2022active}, Gaussian-process-based field reconstruction~\cite{jakkala2025differentiable}, and PDE-governed Bayesian inverse problems~\cite{aretz2025optimal}. 
Derivative-free approaches are also present in the literature, including black-box methods such as evolutionary strategies and Bayesian optimization~\cite{hitz2017adaptive,marchant2014bayesian,francis2019occupancy}, sampling-based methods with tree-pruning heuristics~\cite{chintam2024informed}, and learning-based approaches focused on sequential decision making~\cite{ott2023sequential} and information-aware policies~\cite{popovic2024learning}. All these continuous-trajectory approaches represent smooth vehicle motion and continuous measurements along the path. However, the resulting trajectory optimization problems are often nonconvex and can depend strongly on initialization and local optimization behavior, especially when nonlinear dynamics, obstacle avoidance, sensing decisions, and budget constraints are present \cite{aretz2025optimal,iskandar2026hierarchical}.

An alternative to the continuous-path approach is to constrain the feasible sensor motion along a directed graph, in which either vertices or edges represent sensing locations. The resulting IPP problem contains the orienteering problem as a special case and is therefore NP-hard~\cite{dutta2022informative,dutta2025informative, ott2024approximate}. This graph-based approach enables exact formulations with optimality certificates when solved to completion; however, their computational cost grows rapidly with graph size. This has motivated the development of convex relaxations, mixed-integer formulations, and approximate graph-search strategies that balance solution quality and computational scalability \cite{dutta2025informative, ott2024approximate}. \citet{dutta2022informative} formulated graph-based IPP as a mixed-integer optimization problem that jointly optimizes the selected measurement set and the coefficient vector of a linear estimator, yielding a formulation that is convex in relaxed continuous variables.
\citet{ott2024approximate} introduced an exact mixed-integer convex formulation for node-based informative path planning with relaxation bounds on the objective, and a scalable approximate sequential path-optimization method based on repeated orienteering subproblems. For Gaussian-process active regression, \citet{dutta2025informative} derived a mixed-integer formulation that exploits the optimality of the posterior mean and can return high-quality feasible solutions when terminated early. More recently, \citet{iskandar2026hierarchical} combined a graph-based global planning stage with segment-wise budget allocation and continuous spline refinement, retaining global graph guidance while capturing measurements collected along sensing trajectories and enforcing hard obstacle constraints. Finally, \citet{xygkis2016fisher} formulated D-optimal sensor placement for state estimation in distribution smart grids as a convex problem, in which each candidate sensor contributes an affine Fisher information term and a branch-and-bound procedure selects a prescribed number of units.

\subsection{Contributions and Outline}

We propose a graph-based path optimization for the optimal design of a sensor path that can be solved to global optimality. We do so by leveraging the well-established theory behind global optimization of paths on graphs and mixed-integer programming algorithms. The optimal graph paths may then be used as high-quality initial guesses for local nonlinear programming-based trajectory optimization algorithms, which in turn yield continuous sensor trajectories constrained by the sensor maneuverability rather than by graph edges~\cite{aretz2025optimal,neuberger2026path}.

% Preamble requirements:
%   \usepackage{tikz}
%   \usepackage{hyperref}
%   \usepackage{cleveref}   % load after hyperref
%   \usepackage{adjustbox}
%   \usetikzlibrary{arrows.meta}
% Usage:
%   \begin{adjustbox}{max width=\textwidth, max totalheight=0.9\textheight, center}
%     \input{flowchart}
%   \end{adjustbox}
\begin{figure}[!hbtp]
\centering
\begin{tikzpicture}[
  box/.style     = {font=\footnotesize, draw, align=center, text width=#1, minimum height=1.2cm, inner sep=4pt},
  box/.default   = 3.1cm,
  sub/.style     = {box=#1, dashed},
  sub/.default   = 3.1cm,
  flow/.style    = {line width=1.6pt, -{Stealth[length=7pt]}},
  trunk/.style   = {line width=1.6pt},
  link/.style    = {dashed},
]

% ---------- Part 1 ----------
\node[box=6cm] (opt) at (0,0)
  {Optimization Problem\\ and\\ Optimal Experimental Design\\ on Graphs\\
   (\Cref{subsec:inv_prob}--\Cref{subsec:graph})};
\node[box=4cm] (obj) at (0,-2.6) {Objective Functions\\ (\Cref{subsec:obj})};
\node[sub] (dopt)  at (-4,-4.7) {D-Optimality};
\node[sub] (aopt)  at (0,-4.7)  {A-Optimality};
\node[sub] (meopt) at (4,-4.7)  {ME-Optimality};

\draw[flow] (opt) -- (obj);
\draw[link] ([xshift=-10mm]obj.south) -- (dopt.north);
\draw[link] (obj.south) -- (aopt.north);
\draw[link] ([xshift=10mm]obj.south) -- (meopt.north);

\draw[trunk] (dopt.south)  |- (0,-5.8);
\draw[trunk] (meopt.south) |- (0,-5.8);

% ---------- Part 2 ----------
\node[box=4.4cm] (form) at (0,-7.3) {Formulations for\\ Two Solution Approaches};
\draw[flow] (aopt.south) -- (form.north);
\node[box=3.6cm] (comb) at (-3.8,-9.2)
  {Combinatorial\\ Formulation\\ (\Cref{subsec:combopt})};
\node[box=3.6cm] (mip) at (3.8,-9.2)
  {Mixed-Integer\\ Formulation\\ (\Cref{subsec:MIP})};
\node[box=3.8cm] (alg) at (-3.8,-11.3) {Enumerative (GraphOPT)\\ Algorithm};
\node[sub] (strat) at (-5.7,-13.5) {Strategies\\ (\Cref{subsec:graphOPT})};
\node[sub] (pseudo) at (-1.9,-13.5)
  {Pseudocode\\ and Performance\\ (\Cref{subsec:pseudocode})};
\node[sub=3.8cm] (chol) at (3.8,-11.3)
  {Necessary Reformulations\\ for Explicit Solvers\\ (\Cref{subsubsec:Cholesky})};

\draw[flow] ([xshift=-2mm]form.south) -- ++(0,-0.3) -| (comb.north);
\draw[flow] ([xshift=2mm]form.south)  -- ++(0,-0.3) -| (mip.north);
\draw[flow] (comb) -- (alg);
\draw[link] ([xshift=-8mm]alg.south) -- (strat.north);
\draw[link] ([xshift=8mm]alg.south)  -- (pseudo.north);
\draw[link] (mip) -- (chol);

\draw[trunk] (strat.south) |- (0,-14.7);
\draw[trunk] (chol.south)  |- (0,-14.7);

% ---------- Part 3 ----------
\node[box] (num)   at (-5.85,-16.6) {Numerical\\ Experiments};
\node[box] (desc)  at (-1.95,-16.6) {Experiment\\ Description\\ (\Cref{subsec:problem})};
\node[box] (space) at (1.95,-16.6)
  {Design Space\\ Characteristics\\ (\Cref{subsec:des_space})};
\node[box] (comp)  at (5.85,-16.6)
  {GraphOPT vs. MIP\\ Comparison\\ (\Cref{subsec:perf_comp})};

\draw[flow] (0,-14.7) -- (0,-15.4) -| (num.north);
\draw[flow] (num) -- (desc);
\draw[flow] (desc) -- (space);
\draw[flow] (space) -- (comp);
\end{tikzpicture}
\caption{Diagram of the paper structure.}
\label{fig:flow_diagram}
\end{figure}
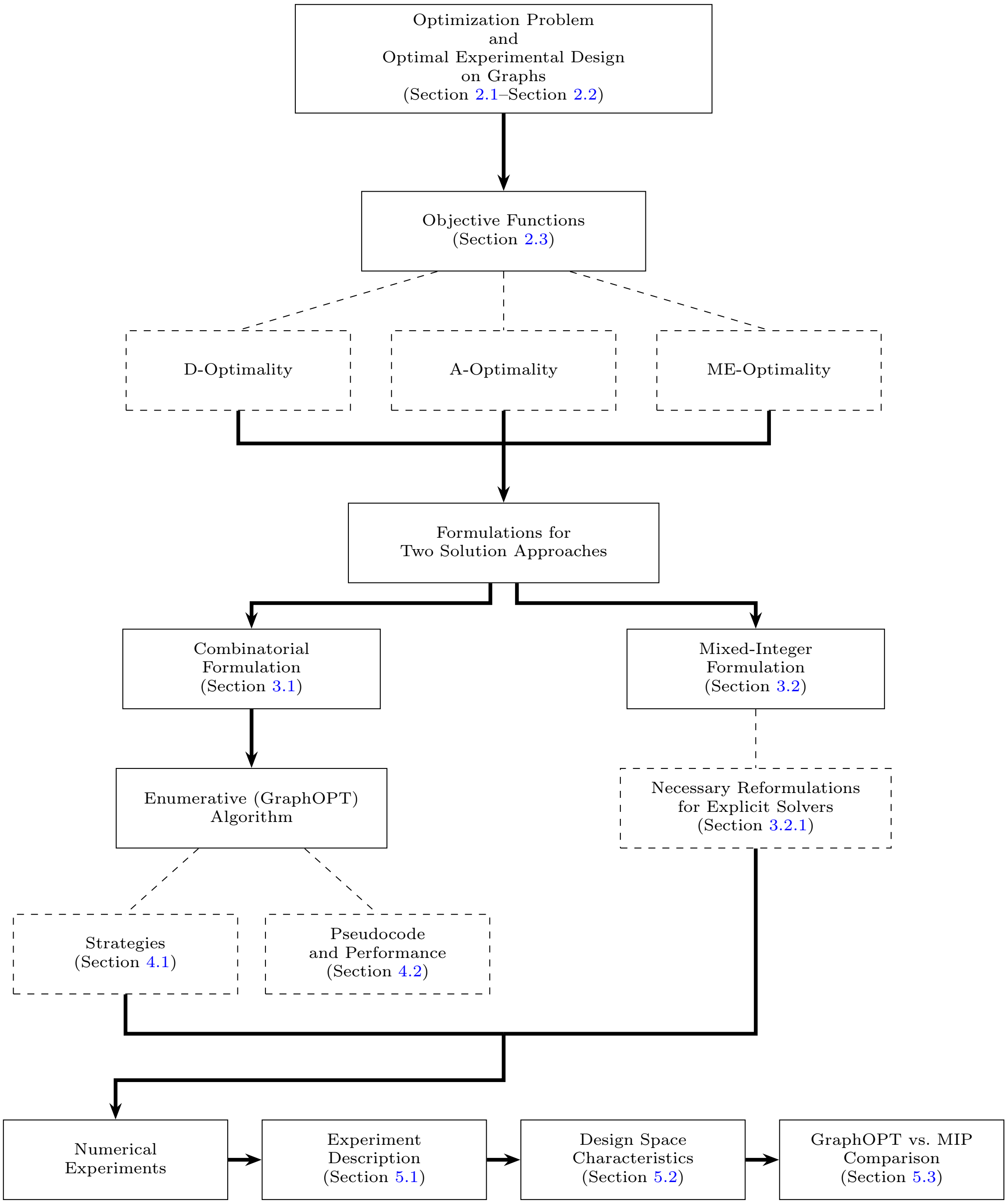

We provide a comprehensive, self-contained derivation of all the steps taken to establish our graph-based path OED problem, including the edge-wise linear inverse problem formulation. We then present two solution strategies, one based on an efficient enumeration strategy and one that takes an explicit mixed-integer nonlinear programming (MINLP) solution approach, filling an existing literature gap. For the enumeration strategy, we propose a parallel algorithm that is accelerated by length-based pruning and a sub-enumeration routine. The enumerative algorithm is compared to several state-of-the-art MINLP solvers that use different algorithms and solution approaches. A key feature of our work is the prescription of matrix factorizations (part of the objective function evaluation) as constraints for the MINLP problems, which enables continuous relaxations of the convex problem.

The two approaches are evaluated numerically on an advection-diffusion benchmark problem, where the right-hand side (RHS) of the PDE is the set of source terms to be reconstructed.
We benchmark convergence to the global optimum, wall time, and scalability with the number of inversion parameters and the size of the combinatorial space. 

\Cref{fig:flow_diagram} illustrates the structure of the paper.
\Cref{sec:problem_formulation} derives the linear inverse problem, introduces the OED objective functions, and shows how the Fisher information matrix of a path decomposes into edge-wise contributions over a graph.
\Cref{sec:sol_approaches} presents the combinatorial and the equivalent mixed-integer formulations of the graph-based path OED problem, including the factorization-based reformulations of the objective functions.
\Cref{sec:algorithm} describes our enumerative algorithm, GraphOPT, together with its length-based pruning, sub-enumeration, and parallelization strategies.
\Cref{sec:results} briefly reviews the MINLP solvers used for comparison and then benchmarks GraphOPT against these solvers on an advection-diffusion problem for different objectives, numbers of parameters, and path-length budgets.
\Cref{sec:conclusions} summarizes our findings and outlines future work.
The appendices contain the derivation of the noise model, the convexity proofs, the analytical gradients of the objectives, and the description of the advection field.
\section{Problem Formulation}
\label{sec:problem_formulation}
This section outlines the formulation of the components of the optimal experimental design problem.
In \Cref{subsec:inv_prob}, we detail the linear inverse problem we solve to reconstruct a discrete set of parameters $\boldsymbol{m}$ from a set of sensor measurements $\boldsymbol{d}_{obs}$, following the formulation established in \cite{aretz2025optimal}. 
\Cref{subsec:graph} introduces the graph notation used for the sensor path.
Finally, \Cref{subsec:obj} presents the set of objective functions used in this work.

\subsection{Linear Inverse Problem}
\label{subsec:inv_prob}

We consider a 2D domain $\Omega \subset \mathbb{R}^2$, representative of a spatial domain where local topography is neglected.
We note that the problem formulation can be extended to higher dimensions. However, we restrict our work to $\mathbb{R}^2$ for consistency with previous literature and to exploit planar graphs for trajectory optimization, as discussed later in \Cref{subsec:graph}. Note that nonplanar graphs can also be used with our formulation, as long as the discrete measurement points of two distinct edges do not overlap (see \Cref{subsec:graph}).
This domain does not need to be simply connected; that is, it may contain holes or obstacles that our sensor cannot move through.
We restrict our measurements to paths through a graph whose edges are contained within well-defined regions of the domain $\Omega$.

\subsubsection{The Forward Problem}

We define a stationary, second-order, linear PDE on the domain $\Omega\subset \mathbb{R}^2$, with right-hand-side source term $m\in L^2(\Omega)$ and appropriate boundary conditions:
\begin{equation}
\label{pde}
    \mathcal{A}(x,u,\mathcal{D}u, \mathcal{D}^2u) = \ m(x) \quad \rm{in} \ \Omega
\end{equation}
where $\mathcal{D}$ and $\mathcal{D}^2$ represent first- and second-order derivative operators. In all numerical experiments below, we assume that \eqref{pde} is equipped with homogeneous Dirichlet boundary conditions,
\begin{equation} \label{tracezero}
    u = 0 \quad \rm{on} \ \partial\Omega.
\end{equation}
We note that, in the fully general setting, the system \eqref{pde} could have any boundary conditions (provided they are sufficient for the existence and uniqueness of a solution). 

Furthermore, we limit our investigation to steady-state problems, so that the states $u$ are measured at most once by the sensor. For our graph-based approach, this means that the edge-wise measurement can be stored and reused for multiple path evaluations. A time-dependent field would require storing one edge measurement for each time step, increasing the number of possible path combinations and the combinatorial complexity of the problem.
Practically, a steady-state problem can represent either steady-state physical phenomena (e.g., temperature distribution at equilibrium) or phenomena with a characteristic length scale much larger than the measurement one (e.g., the movement of an ice shelf vs. the flight time of a sensor-equipped aircraft). 

With this established, we assume that the problem is well-posed so that there exists a unique solution $u\in H^1_0(\Omega)$, where $H^1_0(\Omega)$ is the space of all trace-zero (satisfying \eqref{tracezero}) functions in $L^2(\Omega)$ with gradients in $[L^2(\Omega)]^2$. Depending on the form of $\mathcal{A}$, the solution $u$ may or may not have higher regularity. 

The source term $m(x)$ represents an unknown quantity of interest to be reconstructed. Here, it appears as a right-hand side forcing term in the interior of $\Omega$, but we note that our results hold in more general cases, such as when the unknown quantity appears as a boundary condition. In fact, the only assumption needed for this work is that the quantity of interest inherits the linearity of \eqref{pde}.

We now define the solution operator of the PDE $\mathcal{F}:L^2(\Omega) \to H^1(\Omega)$ that linearly maps a given source $m(x)$ to the scalar solution state $u$ by
\begin{equation}
    u(x) = \mathcal{F}[m](x).
    \label{eq:PDEstate}
\end{equation}

For each valid path ${p}$ over our graph, let ${p}(s): [0,1] \to \Omega$ be its parametrization by $s\in [0,1]$, where ${p}(0)$ and ${p}(1)$ represent the initial and terminal points of the path, respectively. We then define a measurement functional (or observation operator) of a state $u$ as the integral transform
\begin{equation}
    d(s;u,{p}) = \int_{\Omega} u(x)\Phi(x,{p}(s)) dx,
    \label{eq:measurement}
\end{equation}
where the kernel function $\Phi : \Omega \times \Omega \rightarrow \mathbb{R}$ defines the local integration weight around the measuring point $x$, as explained below.

For a fixed state solution $u$ of \eqref{pde} and path ${p}$, the mapping $s \mapsto d(s;u,{p})$ represents the measurement of the state at the point ${p}(s)$ along the path. Thus, we may intuitively think of $\Phi$ as the ``shape'' of the region captured by the sensor when taking a measurement at a given point. In practice, this may be influenced by factors including hardware sensitivity and uncertainty in either the measurements or the sensor location. Practical examples include pointwise measurements (where $\Phi$ is the Dirac delta function), a uniform ball centered around $x$, or a 2D Gaussian distribution~\cite{aretz2025optimal}. We note that pointwise measurements require sufficient regularity in $u$.

\medskip

We now move on to the finite-dimensional approximation of $m(x)$.
Let $\{ \phi_1,\phi_2,\dots,\phi_M\}$ be a set of linearly independent functions in $L^2(\Omega)$ and define the $M$-dimensional subset
\begin{equation*}
    V = \rm{span}\{ \phi_1,\phi_2,\dots,\phi_M\} \subset L^2(\Omega).
\end{equation*}

We then define $m_V(x) \in V$ to be the approximation of $m(x)$ in $V$ obtained in an appropriate manner (e.g., orthogonal projection). We then write $m_V$ as a linear combination of the basis functions,
\begin{equation}\label{fdim}
    m_V(x) = \sum_{i=1}^M m_i \phi_i(x),
\end{equation}
from which we may define the coefficient vector $\boldsymbol{m} = [m_1, m_2, \dots,m_M]^T \in \mathbb{R}^M$. 

By the linearity of \eqref{pde}, we may substitute \eqref{fdim} into \eqref{eq:PDEstate} to obtain
\begin{equation}
    \mathcal{F}[m_V](x) = \sum_{i=1}^M m_i\mathcal{F}[\phi_i](x)
\end{equation}

Let us now define a \textit{basis function-observable mapping} $s \mapsto g_i[{p}](s)$ for each $\phi_i$, $i=1,\dots,M$ at a point $s\in [0,1]$ along path ${p}$ by
\begin{equation}
    g_i[{p}](s) := d(s;\mathcal{F}[\phi_i], {p}(s))= \int_\Omega \mathcal{F}[\phi_i](x) \Phi(x,{p}(s))dx.
    \label{eq:param_to_observ}
\end{equation}

It then follows from the linearity of our solution operator \eqref{eq:PDEstate} that, for $m_V \in V$ and point $s$ along path $p$, we have 
\begin{equation}\label{Vectorg}
    d(s;\mathcal{F}(m_V),{p}) = \sum_{i=1}^M m_i g_i[{p}](s) = \boldsymbol{m}^T \begin{bmatrix}
        g_1[{p}](s) \\
        g_2[{p}](s) \\
        .\\
        .\\
        .\\
        g_M[{p}](s) 
    \end{bmatrix}.
\end{equation}
Next, we take discrete measurements at $D$ points $s_1<s_2<\dots<s_D \in [0,1]$ along a path $p$. We define the vector $\boldsymbol{p} \in \mathbb{R}^D$ such that
\begin{equation}
    \boldsymbol{p} := [p(s_1),p(s_2),\dots,p(s_D)]^T.
\end{equation}
In the following, we write $g_j(\boldsymbol{p}_i)$ for $g_j[p](s_i)$, where $\boldsymbol{p}$ is the above-defined discrete measurement of the path $p$.
Finally, we define a basis function-observable \textit{matrix} $G(\boldsymbol{p}) \in \mathbb{R}^{D\times M}$ to be the matrix 
\begin{equation} \label{eq:G_assembly}
\left[ G(\boldsymbol{p})\right]_{i,j} := g_j(\boldsymbol{p}_i), \quad i=1,
    \dots,D, \quad j=1,\dots,M.
\end{equation}
From this, we see that taking the inner product of the $i$-th row of $G(\mathbf{p})$ with the parameter vector $\mathbf{m}$ is equivalent to evaluating the right-hand side of \eqref{Vectorg} at the point $s_i$. We may therefore define a discrete \textit{parameter-to-observable map} for a set of discrete observations along path $\mathbf{p}$ and parameters $\mathbf{m}$ via the matrix operation
\begin{equation}
\boldsymbol{d}_{\text{model}} = G(\mathbf{p})\mathbf{m}.
    \label{eq:param_to_observ_decomp}
\end{equation}

\subsubsection{The Inverse Problem}

\citet{stuart2010inverse} highlights the equivalence between Bayesian and deterministic linear inverse problem formulations. Using the latter formulation and the linear parameter-to-observable map from \eqref{eq:param_to_observ_decomp}, the finite-dimensional parameter reconstruction problem is written as:
\begin{equation}
    \minimize_{\scriptscriptstyle \boldsymbol{m}} \quad \boldsymbol{J(m)} = \frac12 || G(\boldsymbol{p})\boldsymbol{m} - \boldsymbol{d}_{obs}||^2_{C^{-1}_{\text{\tiny noise}}} + \frac12 ||\boldsymbol{m} - \boldsymbol{m}_0||^2_{\Sigma_{\prior}^{-1}}
    \label{eq:inv_prob_obj}
\end{equation}
where $C^{-1}_{\text{\tiny noise}}$ is the inverse of the measurement noise covariance matrix and $\boldsymbol{m} - \boldsymbol{m}_0$ is a regularization term based on prior information weighted by a prior covariance $\Sigma_{\prior}^{-1}$.
From a Bayesian perspective, $\boldsymbol{m}_0$ and $\Sigma_{\prior}^{-1}$ are respectively the mean and covariance of the prior distribution.

The closed-form solution of \eqref{eq:inv_prob_obj} for its minimizer and Hessian is given by:
\begin{align}
    \boldsymbol{m_p} &= \Sigma_{\post}(\boldsymbol{p})\left(G^T(\boldsymbol{p})C^{-1}_{\text{\tiny noise}}\boldsymbol{d}_{obs} +\Sigma_{\prior}^{-1}\boldsymbol{m}_0 \right) \label{eq:map},\\ 
    H(\boldsymbol{p}) &= \Sigma_{\post}(\boldsymbol{p})^{-1} = G^T(\boldsymbol{p})C^{-1}_{\text{\tiny noise}}G(\boldsymbol{p}) + \Sigma_{\prior}^{-1}\label{eq:Hessian}.
\end{align}
Note that the posterior covariance $\Sigma_{\post}$, which is used in the OED objective function (see \Cref{subsec:obj}), does not depend on the field measurements $\boldsymbol{d}_{obs}$. This means that, for a linear inverse problem, the optimal path planning does not depend on the measured quantities---only the parameter estimate $\boldsymbol{m_p}$ does.
The inverse of the Hessian represents the inverse covariance matrix of the maximum a posteriori parameters $\boldsymbol{m_p}$.
Because $\nabla\boldsymbol{J(m)}=0$ at the minimizer, the Hessian provides sensitivity information of $\boldsymbol{d}_{obs}$ with respect to $\boldsymbol{m}$.
The first term in \eqref{eq:Hessian} is known as the Fisher information matrix~\cite[Sec. 1.5.2]{fedorov2024model}:
\begin{equation}
\mathbf{M} = G^T(\boldsymbol{p})C^{-1}_{\text{\tiny noise}}G(\boldsymbol{p})
\label{eq:Fisher}
\end{equation}

\subsubsection{The Matrix $C_{\text{noise}}^{-1}$}
\label{subsubsec:noise_model} 

We assume some uncertainty in the observations along our paths due to the presence of random noise in our measurements. Thus, we take $C_{\text{noise}}$ to be the noise covariance matrix encoding the correlation between noisy measurements in this process. We derive this matrix by the method used in \cite{aretz2025optimal}.

To derive $C_{\text{noise}}$, we consider the one-dimensional differential equation with solution $v \in H^{1}_0((0,T))$
\begin{equation}\label{pde1D}
- v'' + k^{-1} v = f,
\qquad v'(0) = v'(T) = 0,
\end{equation}
where $k$ is a constant and $f$ is a forcing term in some appropriate function space. In this work, we use $k=0.01$.

We then let $\mathcal{C}$ be the formal solution operator of Equation \eqref{pde1D} so that $\mathcal{C}^{-1}$ may be viewed as the formal differential operator associated with this differential equation, and we may write (omitting boundary conditions):
\begin{equation}
    \mathcal{C}^{-1} v = f,
\end{equation}
where $\mathcal{C}^{-1}=-\frac{d^2}{dt^2} + k^{-1} \text{id}$. As discussed in \cite{stuart2010inverse}, the solution operator $\mathcal{C}$ is a valid covariance operator for a Gaussian process. 

In practice, we take a finite-dimensional representation of $\mathcal{C}^{-1}$. In this work, we do this using the finite element method in $1$D with linear Lagrange elements. The result is a tridiagonal matrix. The full derivation and form of this matrix are given in \Cref{appx:1D-mesh_noise}.

\subsection{Defining the Fisher Matrix over a Graph Path}
\label{subsec:graph}

Our sensor trajectory is defined on a graph $(\mathcal{V}, \mathcal{E})$, which in turn is defined by its sets of vertices $\mathcal{V}$ and edges $\mathcal{E}$.
In a practical sense, this approach models sensor navigation through a set of waypoints (the vertices) while measuring data along the path edges.

The graph vertices are labeled by integer indices:
\[\mathcal{V}=\{0, 1, 2, \cdots, T\}.\]
The set of graph edges is defined as a subset of all the possible pairs of vertices of the graph, $\mathcal{E} \subset \mathcal{V} \times \mathcal{V}$. We use a directed-edge notation $(i,j)$ throughout this work. However, the direction of the sensor does not matter for measurement purposes over a steady-state field, so the edges are effectively undirected and $\mathcal{E}$ is symmetric, i.e., if $(i,j) \in \mathcal{E} \text{ then } (j,i) \in \mathcal{E}$.

We only consider planar graphs, meaning that they can be embedded in $\Omega \subset \mathbb{R}^2$ without intersecting edges.
From an information theory standpoint, there is no benefit in measuring at the same location more than once if the data are time-invariant. 

\begin{figure}[!hbtp]
\centering
\includegraphics[width=\textwidth]{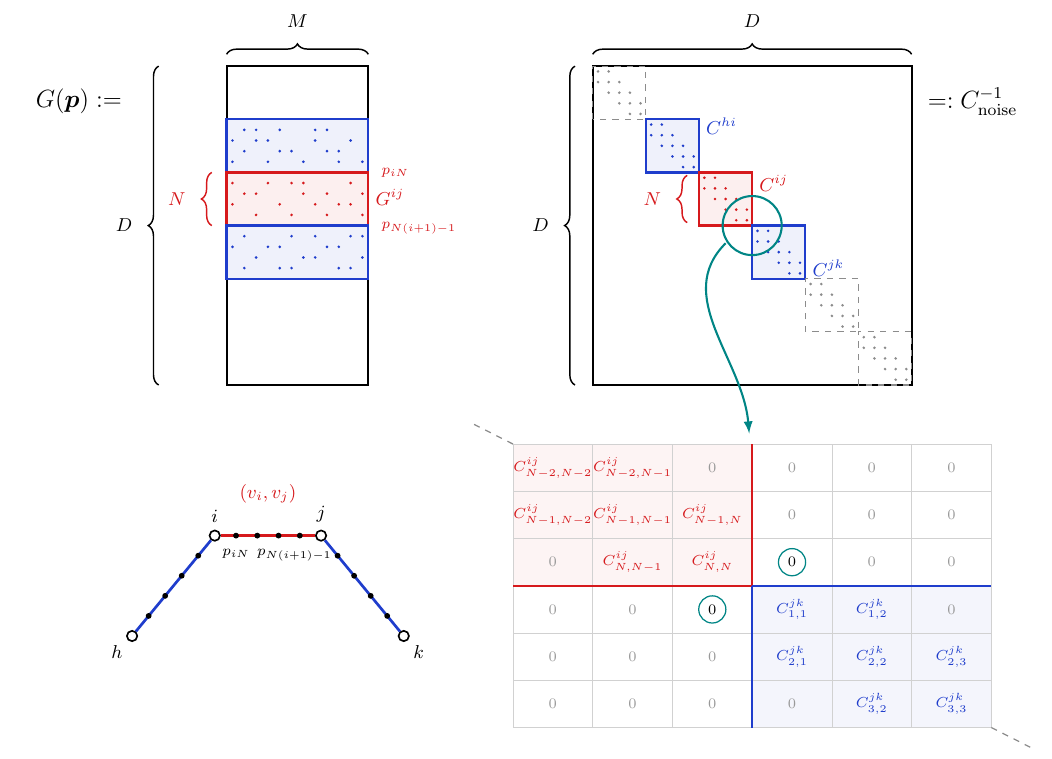}
\caption{Top: Illustration of $G(\boldsymbol{p})$ and $C_{\text{noise}}^{-1}$, highlighting the components for edge $(v_i,v_j)$ in red and adjacent nodes in blue. Bottom right: zoomed view of the area where the $C_{\text{noise}}^{-1}$ blocks for $(v_i,v_j)$ and $(v_j,v_k)$ connect. Bottom left: the edge $(v_i,v_j)$ and its adjacent edges, with black dots representing the locations $p(s)$ where measurements are taken.}
\label{fig:tridiag}
\end{figure}

We define a simple path $\boldsymbol{p}$ as a sequence of $K+1$ distinct vertices $v_i$ (or $K$ edges $(v_i,v_{i+1})$) such that:
\begin{equation}
\boldsymbol{p} = \left(v_0=0,v_1, v_2, \cdots, v_i, \cdots, v_{K+1}=T\right):\quad (v_i,v_{i+1}) \in \mathcal{E},v_i\neq v_j \quad \forall i\neq j\in\{0,\cdots,K\}, 
\label{eq:path_def}
\end{equation}
where we fix $0$ and $T$ as the start and end nodes, respectively.
Each path $\boldsymbol{p}$ can have an arbitrary number of vertices $K+1 \leq N$, which is commonly referred to as the path length in graph theory literature. This definition is not particularly relevant for our problem, as we are more interested in the sensor trajectory length rather than the number of edges contained in it. To avoid confusion, the only path length we will refer to in this work is the Euclidean length of the path over the physical domain over which the sensor moves.
This path length is given by:
\begin{equation} L(\boldsymbol{p}) = \sum_{i=0}^K \ell_{v_iv_{i+1}} \quad \text{with} \quad \ell_{v_iv_{i+1}} = ||\boldsymbol{x}(v_{i+1}) - \boldsymbol{x}(v_i)||_2, \label{eq:length} \end{equation}
with $\boldsymbol{x}(v_i)$ the Cartesian coordinates of vertex $v_i$.
Given a maximum length constraint for a path, we define its residual length $r$ as:
\begin{equation}
    r(\boldsymbol{p}) = L_{max} - L(\boldsymbol{p}).
    \label{eq:res_length}
\end{equation}
We take $N$ discrete measurements along each edge, excluding the nodes, as illustrated for a notional edge at the bottom left of \Cref{fig:tridiag}.
The exclusion of the endpoints is reflected in the structure of the matrices $G(\boldsymbol{p})$ and $C_{\text{noise}}^{-1}$, as highlighted in the top drawings of \Cref{fig:tridiag}.

The $N$ measurements for the $i^{th}$ edge from $p(s_{i\cdot N})$ to $p(s_{N\cdot(i+1)-1})$ (abbreviated to $p_{iN}$ and $p_{N(i+1)-1}$ with a slight abuse of notation) correspond to $N$ rows in $G(\boldsymbol{p})$. We refer to this block of rows as $G^{ij}$. Their corresponding noise is captured by an $N\times N$ block in $C_{\text{noise}}^{-1}$, which we refer to as $C^{ij}$ with some abuse of notation. In Appendix \ref{appx:1D-mesh_noise} we show that $C_{\text{noise}}^{-1}$ is tridiagonal with block structure.
Because the last measurement on one edge and the first measurement on the following one are farther apart than the measurement radius defined by the function $\Phi$ in~\eqref{eq:measurement}, we consider the two measurements uncorrelated.
Consequently, the off-diagonal terms adjacent to the corners of $C_{\text{noise}}^{-1}$ sub-blocks are zero, as highlighted by the drawing at the bottom right of \Cref{fig:tridiag}.

Because of the structure of $G(\boldsymbol{p})$ and $C_{\text{noise}}^{-1}$, the Fisher matrix can be decomposed along the edges $(v_i,v_{i+1})$ that compose the path:
\begin{equation}
\mathbf{M}(\boldsymbol{p}) = G^{T}(\boldsymbol{p}) C_{\text{noise}}^{-1} G(\boldsymbol{p}) = \sum_{i=0}^K G^{{i,i+1}^T} C^{i,i+1} G^{i,i+1}= \sum_{i=0}^K \mathbf{M}_{v_iv_{i+1}}
\label{eq:FisherMatrix_comb}
\end{equation}
with
\begin{equation}
    \mathbf{M}_{v_iv_{i+1}} = \mathbf{M}\left((v_i,v_{i+1})\right),
    \label{eq:M_edge}
\end{equation}
where $(v_i,v_{i+1})$ is the edge connecting nodes $v_i$ and $v_{i+1}$.

This decomposition is useful for implementation purposes, as the matrices $\mathbf{M}_{v_iv_{i+1}}$ can be precomputed and $\mathbf{M}(\boldsymbol{p})$ can be assembled upon evaluation. In addition, this decomposition allows us to prove convexity of the A- and D-optimality criteria.

\subsection{Objective Functions for Optimal Experimental Design}
\label{subsec:obj}

OED problems can be modeled using a range of objective functions that turn the uncertainty/information of the parameter reconstruction (encoded in the Hessian $H(\boldsymbol{p})$ or its inverse $\Sigma_{\post}(\boldsymbol{p})$~\eqref{eq:Hessian}) into a scalar value that can be effectively used as the problem objective. We use three such objective functions throughout this work to compare their convergence behavior and computational cost. The gradients of the D- and A-optimality objectives are derived in \Cref{appx:Dopt_gradients,appx:Aopt_gradients}.

The first is a \textit{D-optimality objective function} that minimizes the (log) determinant of the posterior covariance:
\begin{equation}
\Psi_D(\boldsymbol{p}) := \log\det(\mathbf{\Sigma_{\post}}(\boldsymbol{p})) = \log \det \left( \left(\mathbf{M}(\boldsymbol{p}) + \mathbf{\Sigma_{\prior}}^{-1}\right)^{-1}\right).\label{eq:Doptimality}
\end{equation}
Note that the inverse of the Hessian $H^{-1}(\boldsymbol{p})=\Sigma_{\post}$ does not need to be calculated explicitly since $\det(A^{-1})=\det(A)^{-1}$.
From an information theory standpoint, minimizing the D-optimality criterion corresponds to minimizing the volume of the ellipsoid of uncertainty \cite{chaloner1995bayesian}. This objective function is convex if $\mathbf{M}(\boldsymbol{p})$ is linear in $\boldsymbol{p}$, see~\cite{boyd2004convex}.

The second is an \textit{A-optimality objective function} that minimizes the trace of the posterior covariance:
\begin{equation}
    \Psi_A(\boldsymbol{p}) := Tr(\mathbf{\Sigma_{\post}}(\boldsymbol{p})) = Tr \left(\left( \mathbf{M}(\boldsymbol{p}) + \mathbf{\Sigma_{\prior}}^{-1}\right)^{-1}\right).
    \label{eq:Aoptimality}
\end{equation}
We note that this function represents the sum of the lengths of the semi-axes of the ellipsoid of uncertainty \cite{chaloner1995bayesian}, and is also convex for the sub-relaxation problem~\cite{boyd2004convex}.

Finally, the third is an \textit{ME-optimality objective function}, a modification of the E-optimality criterion that focuses on minimizing the condition number of the posterior covariance:
\begin{equation}
   \Psi_{ME}(\boldsymbol{p}) := \kappa
    \left(
        \Sigma_{\mathrm{post}}(\boldsymbol{p})
    \right)
    =
    \frac{\max_{i\in\{1,...,M\}}\lambda_i}{\min_{i\in\{1,...,M\}}\lambda_i},
    \label{eq:MEoptimality}
\end{equation}
where
\[
    0 < \lambda_1 \le \cdots \le \lambda_M
\]
are the eigenvalues of $\Sigma_{\mathrm{post}}(\boldsymbol{p})$.
Note that $\lambda_1$ is strictly positive because $\mathbf{\Sigma_{\prior}}^{-1} \succ 0$ and $\mathbf{M}(\boldsymbol{p}) \succeq 0$, giving $\mathbf{\Sigma_{\post}} \succ 0$.

Minimizing the ME-optimality objective function translates into minimizing the ratio between the maximum and minimum axis lengths of the ellipsoid of uncertainty, balancing the range of uncertainty over the reconstructed parameters.

Of the three objective functions described above, D- and A-optimality are the most widely used OED metrics. Furthermore, they are convex with respect to the design parameters, as discussed by \citet{boyd2004convex} and derived in \Cref{appx:covx_proofs}. On the other hand, ME-optimality is nonconvex with respect to the design parameters but is often used as a supplementary design metric~\cite{laky2026optimal}.  
In \Cref{appx_sub:MEopt_nonconv}, we show that $\Psi_{ME}(\mathbf{p})$ becomes ``increasingly convex'' as the number of parameters, $M$, increases. This is because the value of the smallest eigenvalue $\lambda_{\text{min}}$, the denominator of \eqref{eq:MEoptimality}, converges to the same constant value for any path with increasing $M$ (see \Cref{fig:ME_optimality_hourglass} in the appendix), effectively turning this metric into E-optimality, which is known to be convex~\cite{boyd2004convex}.

None of the objectives \eqref{eq:Doptimality},~\eqref{eq:Aoptimality}, and~\eqref{eq:MEoptimality} can be directly decomposed as the sum of the objective values calculated per edge. Only the edge-wise Fisher matrices~\eqref{eq:FisherMatrix_comb} can be summed to compose the posterior precision~\eqref{eq:Hessian}. This means that the contribution of an additional edge to the objective depends on the set of edges already in the path. This rules out the use of Dijkstra-type algorithms to solve this problem. However, as discussed in \Cref{sec:algorithm}, we can still draw inspiration from them to solve a graph-based path OED problem.
\section{Formulation of Graph-based Path OED}
\label{sec:sol_approaches}

This section illustrates two complementary formulation approaches for the graph-based OED problem described in \Cref{sec:problem_formulation}.
\Cref{subsec:combopt} presents the combinatorial formulation that is amenable to enumerative algorithms. In particular, this formulation is implemented in the GraphOPT method introduced in this paper and described in \Cref{sec:algorithm}. 

The remainder of the section is dedicated to mixed-integer formulations. Specifically, \Cref{subsec:MIP} details two mixed-integer programming formulations. The first is based on analytic gradients of the implicit eigenvalue solve, necessary to evaluate the objective functions~\eqref{eq:Doptimality},~\eqref{eq:Aoptimality}, and~\eqref{eq:MEoptimality}. The second lifts the problem by introducing matrix variables to represent the eigenvalue computation which are used by some of the MIP solvers in \Cref{sec:results}. We refer to these two formulations as implicit and explicit, respectively.

\subsection{Combinatorial Formulation of OED}
\label{subsec:combopt}

In the most general formulation, we aim to find the path $\boldsymbol{p}$ from the start node to the end node that minimizes a function $\Psi$ and does not exceed a given maximum length $L_{\max}$.

The path $\boldsymbol{p}$ belongs to a set, $\mathcal{P}(K)$, of realizable paths expressed as in \eqref{eq:path_def}: 
\begin{equation}
    \mathcal{P}(K) \coloneqq \big\{\left(v_0=0,v_1, \cdots, v_i, \cdots, v_{K+1}=T\right):
    \{v_i,v_{i+1}\} \in \mathcal{E}, v_i\neq v_j \enskip \forall i \neq j \in \{0,\cdots,K\}\big\}.
    \label{eq:path_def_K}
\end{equation}
Here, the cardinality $K$ of the set of nodes that compose a path, $\boldsymbol{p}$, is explicitly stated as a variable and implicitly bounded by $L_{\text{max}}$.

The full optimization problem in combinatorial form then becomes:
\begin{subequations}
\renewcommand{\theequation}{\arabic{parentequation}.\alph{equation}}
\begin{align}
\minimize_{\boldsymbol{p},K} \quad &\Psi (\boldsymbol{p})\\
\text{subject to}\quad & \boldsymbol{p} \in \mathcal{P}(K)\\ 
& L(\boldsymbol{p}) \leq L_{\max}.
\end{align}%
\label{eq:combopt_problem}%
\end{subequations}%
where $\Psi(\mathbf{p})$ is one of the three objective functions described above.

In \Cref{sec:algorithm}, we introduce an enumerative algorithm that assembles a path iteratively.
As discussed in \Cref{subsec:obj}, the nonlinearity of the objective function with respect to the path edges prevents the application of a Dijkstra-type algorithm to solve this problem. Nevertheless, the queue-based branching approach can be repurposed to search for valid connected paths over the graph.
The combinatorial tree search automatically enforces that the path includes valid edges $\{v_i,v_{i+1}\} \in \mathcal{E}$ and that there are no repeated nodes in a path.

\subsection{Equivalent Mixed-Integer Formulation of OED}
\label{subsec:MIP}

One of the main contributions of this paper is a reformulation of the graph-based OED problem that explicitly represents the matrix factorizations of the OED objective as a set of nonlinear constraints, allowing for efficient solutions through publicly available MINLP solvers. Here, we first introduce the general MIP formulation with an implicit objective function evaluation (namely, the optimizer does not explicitly handle the eigenvalue problem) and define the set of linear constraints for feasible graph paths. Then, we introduce the reformulations necessary to make our problem amenable to explicit solvers.

For MIP formulations, we use indices $i,j \in \mathcal{V}$ to refer to any two vertices connected by a (directed) edge $(i,j)\in \mathcal{E}$ in our graph, and define a valid path using a set of constraints rather than the definition in \eqref{eq:path_def_K}.

We introduce binary variables $\boldsymbol{y} = [y_{0j},\cdots, y_{ij},\cdots, y_{kT}], \text{ with }y_{ij} \in \{0,1\}$ indicating the inclusion of edge $(i,j)$ in the path:
\begin{equation}
    y_{ij} = 1 \iff (i,j) \in \boldsymbol{p},
    \label{eq:desvars}
\end{equation}
where the $ij$ subscript is associated with the edge $(i,j)$.
To avoid measuring the same edge twice in opposite directions, we add the constraint: $y_{ij} + y_{ji} \le 1$.
However, in our case, this constraint does not need to be explicitly implemented because it is implicitly defined by the rest of the constraints, as we show later in this section.

The full-path Fisher matrix~\eqref{eq:FisherMatrix_comb} can now be written as a binary-weighted summation of all the Fisher matrices for individual edges:
\begin{equation}
\mathbf{M}(\boldsymbol{y}) = \sum_{(i,j) \in \mathcal{E}} y_{ij} \mathbf{M}_{ij}
\end{equation}
with $\mathbf{M}_{ij} \neq 0 \iff (i,j) \in \mathcal{E}$.

Note that the path notation in \eqref{eq:M_edge} indicates a directed edge and thus enforces a node ordering. However, for the steady-state fields measured in this work, the node ordering does not affect the measurements, and thus $\mathbf{M}_{ij} = \mathbf{M}_{ji}$.

The set, $\mathcal{Y}$, of feasible assignments $\boldsymbol{y} = [y_{01}, y_{02},\cdots, y_{T-1,T}]$ is defined by the following set of constraints:
\begin{subequations}
\begin{align}
\renewcommand{\theequation}{\arabic{parentequation}.\alph{equation}}
    \boldsymbol{u,y} \in \mathcal{Y} := \quad & \left\{ \sum_{j:(0,j)\in\mathcal{E}} y_{0j} = 1, \quad \sum_{i:(i,N)\in\mathcal{E}} y_{iT} = 1, \label{eq:leave_arrive1} \right.\\
    & \quad y_{j0} = 0\quad\forall j:(j,0)\in\mathcal{E}, \quad y_{Ti} = 0\quad\forall i:(T,i)\in\mathcal{E} \label{eq:leave_arrive2} \\
    &\quad \sum_{i:(i,k)\in\mathcal{E}} y_{ik} = \sum_{j:(k,j)\in\mathcal{E}} y_{kj}
    \qquad \forall\, k \in \mathcal{V}\setminus\{0,T\} \label{eq:vertex_flow} \\ 
    &\quad \sum_{i:(i,k)\in\mathcal{E}} y_{ik} \le 1, \quad \sum_{j:(k,j)\in\mathcal{E}} y_{kj} \leq 1
    \qquad \forall\, k \in \mathcal{V}\setminus\{0,T\} \label{eq:visitedatmostonce} \\
     &\quad q_j \;\ge\; q_i + 1 - (T+1)\,(1 - y_{ij})
    \qquad \forall\, (i,j) \in \mathcal{E} \;\text{ with } j \ne 0,\; i \ne T
    \label{eq:subtour1}\\ 
    &\quad q_v \in \mathbb{R}, \quad 0 \le q_v \le T \quad \forall\, v \in \mathcal{V},
    \qquad q_0 = 0, \qquad |\mathcal{V}| = T+1 \label{eq:subtour2} \\
    &\quad \left.\sum_{(i,j)\in\mathcal{E}} y_{ij}\, l_{ij} \leq L_{\max} \label{eq:len_constraint} \right\}.
\end{align}%
\label{eq:binary_set}%
\end{subequations}%

Equations \eqref{eq:leave_arrive1} and \eqref{eq:leave_arrive2} enforce the necessary constraints on our initial and final nodes. Specifically, \eqref{eq:leave_arrive1} enforces that only one path edge departs the origin node $0$ and only one different edge arrives at the final node $N$, while equation \eqref{eq:leave_arrive2} ensures that no edges arrive at the origin or depart the final node. We additionally impose ``flow conservation'' and ``no-loop'' constraints on our problem, as equation \eqref{eq:vertex_flow} enforces that every interior, nonterminal edge has a corresponding outbound edge, and equation \eqref{eq:visitedatmostonce} ensures that each node $k$ is visited at most once. 

Next, we see that equations~\eqref{eq:subtour1} and \eqref{eq:subtour2} define the Miller--Tucker--Zemlin (MTZ) ``sub-tour'' elimination constraints~\cite{miller1960integer}, which enforce that all the path edges are connected and that there are no separate loops or sub-paths. These constraints involve an auxiliary continuous variable $q$ associated with each node. The auxiliary variable values must satisfy \eqref{eq:subtour1}.
Finally, \eqref{eq:len_constraint} imposes the maximum length $L_{max}$ of the path.
Note that these constraints are well defined for sub-problem relaxations where $y_i \in [0,1]$.

We note that equations \eqref{eq:leave_arrive1}, \eqref{eq:leave_arrive2}, \eqref{eq:vertex_flow}, and \eqref{eq:visitedatmostonce} together implicitly enforce the constraint $y_{ij} + y_{ji} \le 1$ as mentioned above.
This is because, starting from the origin, only a single directed edge can reach the second node on the path due to \eqref{eq:leave_arrive1}. Then, by flow conservation~\eqref{eq:vertex_flow}, another edge needs to leave the second node, but it cannot go back to the previous node because of \eqref{eq:leave_arrive2} (for the second node) and \eqref{eq:visitedatmostonce} (for each following node up to the second-to-last). Continuing this inductively for each node on the path shows that $y_{ij} + y_{ji} \le 1$ is redundant from an implementation perspective.

\medskip

The objective functions for our problem, \eqref{eq:Doptimality}, \eqref{eq:Aoptimality}, and \eqref{eq:MEoptimality}, can now be rewritten as:
\begin{align}
\Psi_D(\boldsymbol{y}) &:= \log \det \left( \left(\sum_{(i,j) \in \mathcal{E}} y_{ij}\mathbf{M}_{ij} + \mathbf{\Sigma_{\prior}}^{-1}\right)^{-1}\right)\label{eq:Doptimality_MIP}\\
\Psi_A(\boldsymbol{y}) &:= Tr \left( \left(\sum_{(i,j) \in \mathcal{E}} y_{ij}\mathbf{M}_{ij} + \mathbf{\Sigma_{\prior}}^{-1}\right)^{-1}\right)\label{eq:Aoptimality_MIP}\\
\Psi_{ME}(\boldsymbol{y}) &:= \kappa \left( \left(\sum_{(i,j) \in \mathcal{E}} y_{ij}\mathbf{M}_{ij} + \mathbf{\Sigma_{\prior}}^{-1}\right)^{-1}\right).\label{eq:MEoptimality_MIP}
\end{align}
The full optimization problem in mixed-integer form then becomes:
\begin{equation}
    \minimize_{\mathbf{u},\mathbf{y} \in \{0,1\}^{|\mathcal{E}|}} \quad \Psi(\mathbf{y}) \quad \text{subject to} \quad (\boldsymbol{u},\boldsymbol{y}) \in \mathcal{Y},
    \label{eq:MIP_problem}
\end{equation}
where the objective $\Psi$ in \eqref{eq:MIP_problem} can be any one of the options $\Psi_D$, $\Psi_A$, or $\Psi_{ME}$ above.

The derivatives for the A- and D-optimality criteria are derived in~\Cref{appx:Dopt_gradients,appx:Aopt_gradients}.
It can be shown that the A- and D-optimality objective functions are convex with respect to $\mathbf{y}$~\cite{boyd2004convex} (see \Cref{appx:covx_proofs} for the proof of convexity).
Conversely, the ME-optimality criterion is nonconvex and presents additional global convergence challenges for MIP solvers.
We do not use solution methods that leverage gradient information to solve problems with this criterion.
All three objective functions can be rewritten in algebraic form using Cholesky or eigenvalue factorizations (\Cref{subsubsec:Cholesky}), which allows MIP solvers to solve the problem more efficiently. 

\subsubsection{Factorization-based Reformulations of the Objective Functions}
\label{subsubsec:Cholesky}

Some MIP solvers allow the user to pass a smooth user-defined function as the objective. Inside this user-defined function, the objective (and its derivatives) can be computed using the most appropriate solvers, e.g., \cite{bonami2008algorithmic}. However, problem \eqref{eq:MIP_problem} is not yet in an appropriate form for these solvers. Therefore, we now introduce a way to reformulate \eqref{eq:MIP_problem} by adding a set of algebraic constraints to replace the implicit Cholesky and eigenvalue factorizations with an explicit set of algebraic equations.
This reformulation results in a mixed-integer, quadratically constrained quadratic programming formulation (with the exception of the $\log$ term that can be linearized).

To begin, we note that $\Sigma_{\post}$ can always be factorized using the Cholesky decomposition. Indeed, as shown in \eqref{eq:Hessian}, $\Sigma_{\post}$ is positive definite because it is the inverse of the positive definite precision matrix $H(\boldsymbol{p})$, which in turn is the sum of the positive definite prior inverse $\Sigma_{\prior}^{-1}$ and positive semidefinite Fisher matrices $\mathbf{M}$~\eqref{eq:Fisher}.

We now derive appropriate reformulations for the objectives \eqref{eq:Doptimality_MIP}, \eqref{eq:Aoptimality_MIP}, and \eqref{eq:MEoptimality_MIP}. Beginning with~\eqref{eq:Doptimality_MIP}, we introduce the lower-triangular matrix $L$ such that:
\begin{equation}
    (LL^{\top})^{-1} := \Sigma_{\post}.
    \label{eq:lower_tri}
\end{equation}
Since $L$ is lower triangular, the objective function can be expressed as:
\begin{equation}
    \log \det(LL^{\top})^{-1} = -2\log \det(L) = -2 \sum_{k=1}^M\log L_{kk}
    \label{eq:logdet_decomp}
\end{equation}

We can now substitute \eqref{eq:logdet_decomp} into the original formulation of the problem \eqref{eq:Doptimality_MIP} and add a set of $M(M + 1)/2$ auxiliary variables (the nonzero entries of $L$) and $M(M + 1)/2$ bilinear constraints to enforce \eqref{eq:lower_tri}, namely enforcing that $L$ is the Cholesky decomposition of the original posterior covariance $\Sigma_{\post}$.

Using the previously defined constraints \eqref{eq:binary_set}, which define the set of binary vectors $\mathcal{Y}$ that represent a feasible path, the optimization problem for the log-D OED objective function can be succinctly written as:
\begin{subequations}
\renewcommand{\theequation}{\arabic{parentequation}.\alph{equation}}\label{eq:nonCon}
\begin{align}
    \minimize_{L, ~ \mathbf{u}, ~ \mathbf{y} \in \{0,1\}^{|\mathcal{E}|}} \quad &-2 \sum_{k=1}^M\log L_{kk} \label{eq:MIP_logDopt}\\ 
    \text{subject to} \quad & (\boldsymbol{u},\boldsymbol{y}) \in \mathcal{Y} \notag \\
    &L_{gg}^{2} + \sum_{r=1}^{g-1} L_{gr}^{2}
    \;=\; \left[\sum_{(i,j)\in\mathcal{E}}y_{ij}M_{ij} + \Sigma_{\prior}^{-1}\right]_{gg} %\;=\; H_{gg}(\boldsymbol{y})
    &&\forall\, g = 1,\dots,M
    \label{eq:chol_diag}
    \\
    &L_{hg} L_{gg} + \sum_{r=1}^{g-1} L_{hr} L_{gr}
    \;=\; \left[\sum_{(i,j)\in\mathcal{E}}y_{ij}M_{ij} + \Sigma_{\prior}^{-1}\right]_{hg} %\;=\; H_{hg}(\boldsymbol{y})
    &&\forall\, 1 \le g < h \le M.
    \label{eq:chol_offdiag}
\end{align}%
\end{subequations}%

The objective \eqref{eq:MIP_logDopt} consists of a sum of nonlinear (logarithmic) functions of variables $L_{kk}$.
However, some MIP solvers only accept linear or quadratic cost functions. To make the D-optimality formulation amenable to these solvers, we use an additional set of slack variables $s_k$ such that
\begin{equation}
    s_k \leq \log(L_{kk}) \quad \forall\, k = 1,\dots,M,
    \label{eq:Dopt_slackvar_cons}
\end{equation}
which enter the objective directly
\begin{equation}
    \Psi_D = -2 \sum_{k=1}^Ms_k.
\end{equation}
A nonnegative bound $s_k \geq 0$ can be prescribed to prevent the auxiliary variables used to enforce the Cholesky factorization from becoming negative, which would contradict the fact that the Hessian matrix $H(\boldsymbol{y})$ is provably positive definite.

We note that the addition of the bilinear equality constraints \eqref{eq:chol_diag} and \eqref{eq:chol_offdiag} makes this problem nonconvex. However, in our numerical experiments in \Cref{sec:results}, we observe the somewhat surprising result that the local optimization solvers applied to this nonconvex problem still converge to the global minimum.

\medskip

We can similarly reformulate the A-optimality criterion. We introduce both the factorization matrix $L$ from \eqref{eq:lower_tri} and an additional lower-triangular auxiliary matrix:
\begin{equation}
    Z := L^{-1},
    \label{eq:L_inv}
\end{equation}
which is imposed through
\begin{equation}
    LZ = I.
    \label{eq:inverse_MIP}
\end{equation}
Because $Z$ is lower triangular, this formulation adds $M(M+1)/2$ new auxiliary variables:
\begin{equation}
    Z_{k\ell} \in \mathbb{R} \quad \text{for } 1 \le \ell \le k \le M .
    \label{eq:var_Z}
\end{equation}
Equation \eqref{eq:lower_tri} can be rewritten in terms of $Z$:
\begin{equation}
    (LL^{\top})^{-1}
    =
    L^{-\top}L^{-1}
    =
    Z^{\top}Z,
\end{equation}
and then this new expression can be substituted into \eqref{eq:Aoptimality} to obtain an expression 
\begin{equation}
    \operatorname{Tr}
    \left(
        (LL^{\top})^{-1}
    \right)
    =
    \operatorname{Tr}(Z^{\top}Z)
    =
    \|Z\|_F^2.
    \label{eq:Aopt_decomp}
\end{equation}
Therefore, the A-optimal graph-OED problem can be written as:
\begin{subequations}
\renewcommand{\theequation}
{\arabic{parentequation}.\alph{equation}}
\begin{align}
    \underset{
        L,\,Z,\,
        \mathbf{u}, ~\mathbf{y}\in\{0,1\}^{|\mathcal{E}|}
    }{\operatorname{minimize}}
    \quad &
    \sum_{g=1}^{M}
    \sum_{h=1}^{g}
    Z_{gh}^{\,2}
    \label{eq:A_cholesky_objective}
    \\
        \text{subject to} \quad & (\boldsymbol{u},\boldsymbol{y}) \in \mathcal{Y} \notag
    \\
    & L_{gg}^{2} + \sum_{r=1}^{g-1} L_{gr}^{2}
    \;=\; \left[\sum_{(i,j)\in\mathcal{E}}y_{ij}M_{ij} + \Sigma_{\prior}^{-1}\right]_{gg} %\;=\; H_{gg}(\boldsymbol{y})
    &&\forall\, g = 1,\dots,M \notag \\
    &L_{hg} L_{gg} + \sum_{r=1}^{g-1} L_{hr} L_{gr}
    \;=\; \left[\sum_{(i,j)\in\mathcal{E}}y_{ij}M_{ij} + \Sigma_{\prior}^{-1}\right]_{hg} %\;=\; H_{hg}(\boldsymbol{y})
    &&\forall\, 1 \le g < h \le M \notag \\
    &
    \sum_{r=h}^{g} L_{gr} Z_{rh} = \delta_{gh},
     &&\forall 1 \le h \le g \le M.
    \label{eq:A_cholesky_Zinverse}
\end{align}%
\end{subequations}%
As before, the additional constraints (namely the bilinear equality constraints) make this problem nonconvex. However, local solvers remain effective at solving this problem.

\medskip

Finally, to formulate the ME-optimality criterion, we introduce the following quantities to avoid the trilinear expression \(Q\Lambda Q^\top\) in the eigenvalue factorization:
\begin{equation}
    R := Q\Lambda,
    \label{eq:MEopt_RQlambda}
\end{equation}
and
\begin{equation}
    H(\mathbf y)=RQ^\top,
    \label{eq:MEopt_HRQ}
\end{equation}
where
\begin{equation}
    I = Q^{\top}Q.
    \label{eq:MEopt_IQQ}
\end{equation}
The ME-optimal graph-OED problem can then be written as:
\begin{subequations}
\renewcommand{\theequation}
{\arabic{parentequation}.\alph{equation}}
\begin{align}
    \underset{
        \substack{
           \mathbf{u}, \mathbf y,Q,R,\\
            \lambda,\kappa
        }
    }{\operatorname{minimize}}
    \quad&
    \kappa
    \label{eq:ME_miqcp_objective}
    \\
        \text{subject to} \quad & (\boldsymbol{u},\boldsymbol{y}) \in \mathcal{Y} \notag
    \\
    &\sum_{k=1}^{M} R_{gk} Q_{hk} \;=\; \left[\sum_{(i,j)\in\mathcal{E}}y_{ij}M_{ij} + \Sigma_{\prior}^{-1}\right]_{gh} %\;=\; H_{gh}(\boldsymbol{y})
    &&\forall 1 \le h \le g \le M
    \label{eq:g_recon}
    \\
    &R_{gh}=Q_{gh}\lambda_h
    &&\forall\, g,h = 1,\dots,M
    \label{eq:g_Rdef}
    \\
    &\sum_{r=1}^{M} Q_{rg} Q_{rh} \;=\; \delta_{gh}
    &&\forall\, 1 \le h \le g \le M
    \label{eq:g_ortho}
    \\
    &\lambda_k \;\le\; \lambda_{k+1}
    &&\forall\, k = 1,\dots,M-1
    \label{eq:g_order}
    \\
    &\lambda_M \;\le\; \kappa\,\lambda_1.
    &&
    \label{eq:g_kappa}
\end{align}
\end{subequations}

Unlike the previous two formulations, the nonconvexity of the objective function, combined with the nonconvexity of the bilinear factorization constraints, makes this problem very challenging for local solvers.

\medskip

\begin{sidewaystable}[!hbtp]
\makebox[\textwidth][c]{%
\begin{tabular}{@{}cccccc@{}} 
\toprule
 \multirow{2}{*}{Objective} & \multirow{2}{*}{Formulation} & \multirow{2}{*}{\# variables} & \multicolumn{2}{ c }{\# constraints }& \multirow{2}{*}{Max constraint density} \\ %[0.5ex] 
 \cmidrule{4-5}
 & & & Nonlinear & Linear & \\
 \cmidrule{1-6}
  \multirow{4}{*}{$\Psi_D$} & Implicit &$|\mathcal{E}| + |\mathcal{V}|$ & 0 & $3 + 3(|\mathcal{V}|-2) + |\mathcal{E}| $& $|\mathcal{E}| - (\kappa_0+\kappa_T)$ \\
  \cmidrule{2-6}
   & Explicit &$|\mathcal{E}| + |\mathcal{V}| + M(M+1)/2$ & $M(M+1)/2$ & $3 + 3(|\mathcal{V}|-2) + |\mathcal{E}|$& $2M + |\mathcal{E}|$\\ 
  \cmidrule{2-6}
  & Explicit w/slack & $|\mathcal{E}| + |\mathcal{V}| + M(M+1)/2 +M$ & $M(M+1)/2+M$ & $3 + 3(|\mathcal{V}|-2) + |\mathcal{E}|$& $2M + |\mathcal{E}|$ \\
 \cmidrule{1-6}
  \multirow{2.5}{*}{$\Psi_A$} & Implicit &$|\mathcal{E}| + |\mathcal{V}|$ & 0 & $3 + 3(|\mathcal{V}|-2) + |\mathcal{E}|$ & $|\mathcal{E}| - (\kappa_0+\kappa_T)$\\
  \cmidrule{2-6}
  & Explicit &$|\mathcal{E}| + |\mathcal{V}| + M(M+1)$ & $M(M+1)$ & $3 + 3(|\mathcal{V}|-2) + |\mathcal{E}|$ & $2M + |\mathcal{E}|$\\
 \cmidrule{1-6}
  \multirow{2.5}{*}{$\Psi_{ME}$} & Implicit &$|\mathcal{E}| + |\mathcal{V}|$ & 0 & $3 + 3(|\mathcal{V}|-2) + |\mathcal{E}|$ & $|\mathcal{E}| - (\kappa_0+\kappa_T)$\\
  \cmidrule{2-6}
  & Explicit &$|\mathcal{E}| + |\mathcal{V}| + 2M^2+M+ 1$ & $2M^2+M + 1$ & $3 + 3(|\mathcal{V}|-2) + |\mathcal{E}|+ (M-1)$ & $2M + |\mathcal{E}|$\\
 \bottomrule
\end{tabular}
}
\caption{Number of variables, nonlinear and linear constraints, and maximum constraint density for each problem formulation in \Cref{subsubsec:Cholesky}.}
\label{tab:prob_size}
\end{sidewaystable}%
The number of variables and constraints for each objective formulation is listed in \Cref{tab:prob_size}, and we summarize them here.
In this table, we reprise the distinction between implicit and explicit formulations of the MIP problem. The implicit approach~\eqref{eq:MIP_problem} evaluates the nonlinear objective and its derivatives inside a user-defined function, with the optimizer unaware of the internal factorizations required to calculate D-, A-, and ME-optimality. The explicit approaches from \Cref{subsubsec:Cholesky} conversely represent the factorizations as nonlinear constraints and let the optimizer itself solve the matrix factorizations as part of the solution.

For the implicit formulations, the only variables are the edge binary variables $\boldsymbol{y}$ and the MTZ auxiliary variables $\boldsymbol{u}$. Thus, we have $|\mathcal{E}| + |\mathcal{V}|$ variables in all implicit cases. Meanwhile, the set of feasible paths $\mathcal{Y}$~\eqref{eq:binary_set} is defined by a total of $3 + 3(|\mathcal{V}|-2) + |\mathcal{E}|$ linear constraints: 2 from~\eqref{eq:leave_arrive1}, $\kappa_0 + \kappa_T$ from~\eqref{eq:leave_arrive2} (with $\kappa_0$, $\kappa_T$ the cardinality of edges entering the start node and exiting the end node, respectively), $3(|\mathcal{V}|-2)$ from~\eqref{eq:vertex_flow} and~\eqref{eq:visitedatmostonce}, $|\mathcal{E}| - (\kappa_0+\kappa_T)$ from the MTZ constraints, and one length constraint~\eqref{eq:len_constraint}. We note that implicit formulations do not have nonlinear constraints.

The explicit formulations in \Cref{subsubsec:Cholesky} represent the factorizations needed to solve the eigenvalue problems as a set of nonlinear constraints. For these formulations, the different optimality criteria D-\eqref{eq:logdet_decomp}, A-\eqref{eq:Aopt_decomp}, and ME-(\eqref{eq:MEopt_RQlambda},~\eqref{eq:MEopt_HRQ},~\eqref{eq:MEopt_IQQ}) all require different factorizations, so the number of variables and constraints for these explicit formulations varies for each of them. 

For D-optimality, $\Psi_D$ adds $M(M+1)/2$ auxiliary variables and $M(M+1)/2$ nonlinear constraints enforced on the lower-triangular Cholesky factorization matrix~\eqref{eq:chol_diag}~\eqref{eq:chol_offdiag}. When slack variables are needed for this formulation, they introduce an additional $M$ auxiliary variables and $M$ nonlinear constraints. For A-optimality, $\Psi_A$ adds $M(M+1)$ auxiliary variables and constraints due to the additions needed to model the matrix inverse in \eqref{eq:A_cholesky_Zinverse}. For ME-optimality, $\Psi_{ME}$ adds $M^2$ auxiliary variables for the dense matrix $Q$, $M^2$ for the dense matrix $R$, and $M$ for the diagonal matrix $\Lambda$~\eqref{eq:MEopt_RQlambda}. The additional objective variable $\kappa$ brings the total number of auxiliary variables to $2M^2 + M + 1$. 
Enforcing constraints on the lower-triangular entries of \eqref{eq:g_recon} and \eqref{eq:g_ortho}, together with \eqref{eq:g_kappa}, gives a total of $2M^2 + M + 1$ nonlinear constraints. The set of eigenvalue inequalities in \eqref{eq:g_order} adds $M-1$ linear constraints.

Finally, the maximum constraint density is given by the MTZ subtour constraints \eqref{eq:subtour1} for the implicit formulation, by the matrix factorization constraints \eqref{eq:chol_diag} for $\Psi_A$, $\Psi_D$ when $g=M$, and by any of \eqref{eq:g_recon}, \eqref{eq:g_Rdef}, \eqref{eq:g_ortho} for $\Psi_{ME}.$

\section{Enumerative Algorithm for OED on Graphs}
\label{sec:algorithm}

As stated above, this paper proposes two approaches for solving the optimal experimental design problem on graphs. One approach is through MINLP algorithms made possible by the reformulations developed in \Cref{subsec:MIP}. The second, introduced in \Cref{subsec:combopt}, is a novel enumerative algorithm that we have named \textit{GraphOPT}.

GraphOPT is a lightweight enumerative algorithm for solving the combinatorial formulation that does not require any convexity assumptions on the objective or constraint set.
The algorithm is described in full in \Cref{subsec:graphOPT} below. In \Cref{subsec:pseudocode}, we include the pseudocode and internal performance comparisons. Later, in \Cref{subsec:perf_comp}, we show a benchmark for this novel algorithm against three state-of-the-art MINLP solvers applied to the MIP formulation in the previous section.

\subsection{Strategies for Efficient Enumerative Path Search}
\label{subsec:graphOPT}

Conventional shortest-path algorithms (such as Dijkstra and A$^*$) recursively explore the graph by visiting each node at most once. The ``best'' current node is expanded in a greedy fashion until the end point is reached.
Because these algorithms assume fixed weights for each edge and calculate the objective as a sum of the edge weights, at any given iteration only incumbents (i.e., the best path to each node so far) need to be tracked.

As discussed in \Cref{subsec:graph}, the nonlinearity of our objective function prevents the application of such (weighted) shortest-distance (or longest-distance) algorithms, as the additional contribution of a new edge to the objective depends on all preceding edges in the path.
In other words, our algorithm seemingly needs to keep track of \textit{all} possible paths from the starting point to each graph node. 

However, we still wish to draw inspiration from the efficiency that these shortest-path algorithms offer, despite our heavier tracking needs. Thus, we have developed a lightweight enumerative algorithm that efficiently searches for the globally optimal OED path through a graph by recursively exploring partial paths $\boldsymbol{p}$ (``candidate paths'') and excluding those classified as infeasible. In this way, we significantly speed up our search, and the optimal solution is guaranteed to be the global optimum of the OED problem.

We refer to this algorithm as lightweight because of its relatively cheap per-iteration cost compared to MIP solvers. This algorithm can be used to benchmark MIP solvers. Indeed, MIP algorithms are known to require complex and poorly scalable constraint definitions or to rely on convexity and smoothness assumptions. Furthermore, some may not fully parallelize the solver subroutines (such as the LP relaxation solution) or may struggle with load balancing over unbalanced search trees~\cite{gurobi2026nonlinear}.

To make the search efficient, we need to identify the paths to be discarded as early as possible. We propose and implement three different strategies to reduce the computational cost and the total wall time of the enumeration.
Note that we borrow the concept of primal and dual bounds from MIP solvers to indicate the local (i.e., related to the specific path candidate) and current best global (i.e., the incumbent) solutions.

\subsubsection{Length-based pruning}\label{subsubsec:pruning}

Evaluating the length of a given path is straightforward using \Cref{eq:length}.
A naive implementation just enforces $L(p) \le L_{\max}$ at the time of path evaluation.
However, it is possible to identify path candidates whose extensions exceed $L_{\max}$ early in the optimization. Pruning them out of the search queue saves a large number of iterations later.

We use Dijkstra's algorithm to rapidly identify whether (1) a path from the current path candidate to the end node exists and (2) the shortest such path satisfies the length constraint.
If not, the candidate path is pruned. Otherwise, the candidate is added to the path queue.

This constraint evaluation reduces the total number of paths evaluated but increases the per-iteration cost. Moreover, it can be expected that short candidate paths with a relatively large residual length $r$ will satisfy this constraint.
For this reason, we set a user-defined threshold $r_{\ell}$ on the minimum candidate path residual length (e.g., $r_{\ell}=\frac12L_{\max}$). If the path has a larger residual length, then the algorithm keeps branching and accumulating candidate paths in the queue; otherwise, the constraint evaluation is performed and infeasible path candidates are discarded. The impact of this threshold is illustrated later in \Cref{tab:alg_ref_speedups} (\Cref{subsec:pseudocode}).

\subsubsection{Path Sub-enumeration}\label{subsubsec:subenum}
For candidate paths with small residual length, performing an enumeration and objective evaluation of all feasible extensions to the end node can bring additional computational cost savings. Almost all of these path candidates would be added back to the path queue and subject again to the length-based pruning check until they reach the end node. A full enumeration in a small combinatorial space is computationally more efficient than increasing the overall number of iterations and calls to Dijkstra's algorithm.
We set another user-defined threshold on the residual length $r_e$ (e.g., $r_e=0.375~L_{max}$), below which we run the sub-enumeration approach instead of the length-based pruning.

As a heuristic tradeoff, switching to this approach when there are tens of possible path extensions brings considerable speed-ups to the algorithm, as is shown later in this section (\Cref{tab:alg_ref_speedups}).
Estimating a good residual length threshold requires case-by-case fine-tuning, based on the overall $L_{\text{max}}$ and the average length of each edge.

\subsubsection{Parallelization}\label{subsubsec:paralell}
In a standard search, the candidate paths are recursively explored and stored in a heap queue.
Because each candidate path is defined as a unique ordered set of nodes, and so are its extensions, the queue can be split into separate sets assigned to different processors, turning the search into an embarrassingly parallel problem.

\begin{figure}[!hbtp]
\centering
\includegraphics[width=.5\textwidth]{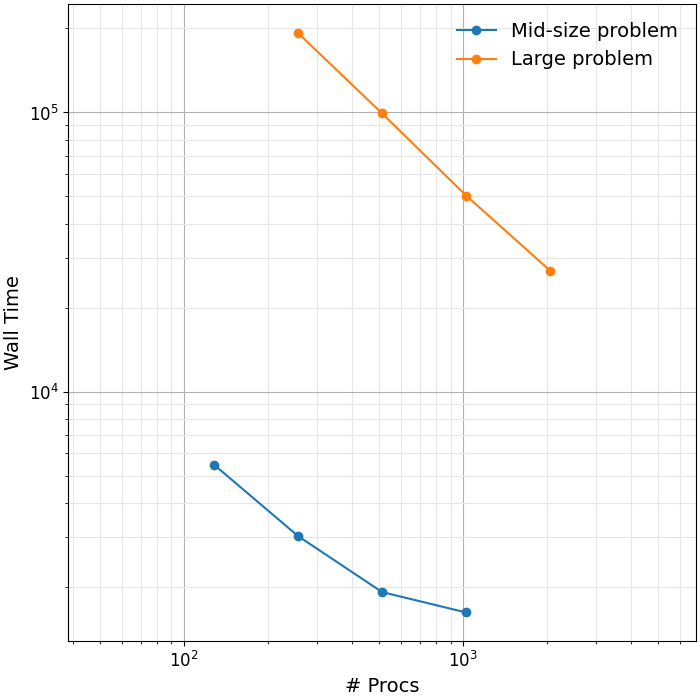}
\caption{Strong scaling study for the parallelized search algorithms on two problems of different $L_{max}$ (and thus different combinatorial space size), ranging from 128 to 2048 CPUs. The scaling study has been performed on Argonne's Laboratory Computing Resource Center (LCRC) Improv cluster, which uses AMD 7713 CPUs.}
\label{fig:parallel_LCRC}
\end{figure}

To minimize load balancing issues, whenever a queue on a single processor is emptied (i.e., the search is finished), the searches on all other CPUs are interrupted, the incumbent is updated, and the remaining sub-queues are reshuffled among all the CPUs to restart the search. This process continues until all queues are empty and the global search is concluded.

A strong scaling study performed on up to 2048 CPUs, shown in \Cref{fig:parallel_LCRC}, proves the excellent scaling of the algorithm on two different problem sizes with an increasing $L_{max}$-constraint.

\subsection{An Enumerative Algorithm for OED over Graphs}
\label{subsec:pseudocode}

Our lightweight algorithm, GraphOPT, is detailed in \Cref{alg:algorithm_recqueue_enumbound_parallel}.
Inspired by Dijkstra-type algorithms, our algorithm recursively explores connected edges and accumulates partial ``path candidates'' until their extension reaches the end node or becomes infeasible, either by exceeding the length constraint or by running out of possible path extensions before reaching the end node.
The tuple $P_i$ introduced in line 2 is a data structure that contains the path candidate objective value, its length, and the set of nodes that compose it.
These candidates are stored in two heap queues $Q$ and $Q_{rec}$ based on their length.
As explained below, $Q$ is intended as a local-processor queue, while $Q_{rec}$ is a global queue used to manage the multiprocessor search.

\begin{algorithm}[ht!]
    \caption{Lightweight enumerative path OED algorithm, with color-coded operations for \textcolor{purple}{parallelization} using a \textcolor{blue}{recovery queue}, the \textcolor{orange}{length-based pruning}, and the \textcolor{olive}{sub-enumeration} step.}
    \label{alg:algorithm_recqueue_enumbound_parallel}
    \begin{algorithmic}[1]
        \Require Graph $(\mathcal{V},\mathcal{E})$, start $v_0=0$, end $v_K=N$, maximum length $L_{\max}$, thresholds $r_l, r_e$
        \Ensure $\mathrm{PBD}=\infty$ \Comment{Global primal (lower) bound}
        \State $P_0 \gets (0,\,0,\,[0])$ \Comment{First path candidate}
        \State $\textcolor{blue}{Q_{\mathrm{rec}}} \gets \textsc{Push}(P_0, \textcolor{blue}{Q_{\mathrm{rec}}})$ \Comment{Max heap, ordered by $f(p)$}
        \While{$\textcolor{blue}{Q_{\mathrm{rec}} \neq \emptyset}$} \Comment{Global loop}
            \State $Q \gets \textcolor{purple}{\textsc{Scatter}(}\textcolor{blue}{Q_{\mathrm{rec}}}\textcolor{purple}{)}$
            \While{$Q \neq \emptyset$} \Comment{Local, single-processor loop}
                \State $\bigl(f(p), L(p), p\bigr) \gets \textsc{Pop}(Q)$, where $p=[0,v_1,\dots,v_k]$
                \ForAll{$(v_k, v_e) \in \mathcal{E}$ \textbf{with} $v_e \notin p$} \Comment{Loop over neighbors}
                    \State $p_e \gets [0,v_1,\dots,v_k,v_e]$
                    \State evaluate $f(p_e)$ and $L(p_e)$
                    \State $r \gets \bigl(L_{\max}-L(p_e)\bigr)/L_{\max}$ \Comment{residual length}
                    \If{$\textcolor{orange}{r < r_l}$}
                        \If{$\textcolor{olive}{r < r_e}$} \Comment{Sub-enumeration}
                            \State \textcolor{olive}{enumerate $P_f \gets \{\,p=[0,\dots,v_k,v_e,\dots,N] : L(p)\le L_{\max}\,\}$}
                            \State \textcolor{olive}{$\mathrm{DBD}(p_e) \gets \min P_f$}
                            \If{$\mathrm{DBD}(p_e) < \mathrm{PBD}$}
                                \State $\mathrm{PBD} \gets \mathrm{DBD}(p_e)$
                            \EndIf
                        \Else \Comment{Shortest extension of $p_e$ to $N$ via Dijkstra}
                            \State \textcolor{orange}{$p_s \gets \arg\min_{p\in P_f} L(p)$}
                            \If{$\textcolor{orange}{L(p_s)\le L_{\max}}$} \Comment{Feasible shortest extension}
                                \State $\textcolor{blue}{Q_{\mathrm{rec,loc}}} \gets \textsc{Push}(P_e, \textcolor{blue}{Q_{\mathrm{rec,loc}}})$ \Comment{Push to recovery queue}
                            \EndIf
                        \EndIf
                    \Else
                        \State $Q \gets \textsc{Push}(P_e, Q)$ \Comment{Push shorter candidates to current queue}
                    \EndIf
                \EndFor
            \EndWhile
            \State $\textcolor{blue}{Q_{\mathrm{rec}}} \gets \textcolor{purple}{\textsc{Gather}(}\textcolor{blue}{Q_{\mathrm{rec,loc}}}\textcolor{purple}{)}$ \Comment{Gather all recovery queues}
        \EndWhile
    \end{algorithmic}
\end{algorithm}

In addition to the graph topology and the edge measurements, the user provides the start and end nodes, the maximum path length, and two parameters $r_{\ell},r_e \in [0,1]$ that set the thresholds at which the normalized residual length $r$~\eqref{eq:res_length} triggers the length-based pruning and the sub-enumeration, respectively.
We select $r_l=0.5$ and $r_e=0.375$ based on our preliminary tests (\Cref{tab:alg_ref_speedups}) for the test cases presented in \Cref{sec:results}.

The bulk of the algorithm consists of two nested $\textsc{WHILE}$ loops. 
The inner loop is executed on each processor, searching over its assigned sub-queue $Q$, while the outer loop manages the queue scattering and gathering through a ``recovery'' queue $Q_{rec}$, coordinating the parallel search.

At the start of the inner loop, the first candidate path $p$ in the queue is selected (line 6) and all possible single-edge extensions $p_e$ (line 7) are evaluated.
Based on the residual length $r$ of $p_e$, one of three branching options is selected.
If $r > r_l$ (i.e., the path is shorter than the smallest threshold), the candidate path is added to the queue and the algorithm moves to the next one.
If $r_e \leq r \leq r_l$, then the length-based pruning is triggered, and the feasible paths are passed to a ``local'' recovery queue $Q_{rec,loc}$, where the accumulated paths will later be broadcast to the outer loop $Q_{rec}$.
Finally, if $r < r_e$, the sub-enumeration search is triggered. None of the resulting paths is pushed to a queue, as they are complete, being either suboptimal or the new lower bound.

Lagged communication ensures that every $N_c$ iterations (by default, $N_c=1000$) the status of all individual processors is checked. Whenever a processor signals that $Q$ is empty, all processors exit the inner $\textsc{WHILE}$ loop and the gather/scatter operations rebalance the individual queues before restarting the search.
The parameter $N_c$ defines the trade-off between synchronization and load balancing. Increasing $N_c$ reduces the syncing lag but increases the idle time of the processor(s) that first empty their $Q$. We observed that reducing $N_c$ to 1 significantly increases the search wall time because of the longer cumulative sync time and the relatively short execution time of single iterations. 

\begin{table}[h!]
\centering
\begin{tabular}{cccc} 
\toprule
  & Visited nodes & Wall time [s] & Speed-up \\ 
 \midrule
 $r_l=0, r_e=0$ & 15050709 & 1523.3 & - \\
 \midrule
 $r_l=0.5, r_e=0$ & 324677 & 31.5 & 48x \\
 \midrule
 $r_l=0.5, r_e=0.375$ & 55921 & 3.6 & 423x \\
 \bottomrule
\end{tabular}
\caption{Impact of the length-based pruning and the sub-enumeration routine on the performance of \Cref{alg:algorithm_recqueue_enumbound_parallel}.}
\label{tab:alg_ref_speedups}
\end{table}

\Cref{tab:alg_ref_speedups} shows the impact of the length-based pruning and sub-enumeration for several values of $r_l,r_e$ on a small case (the case of \Cref{subsec:des_space} with $L_{max}=20$).

We ran a short search and identified useful parameter values, $r_l=0.5, r_e=0.375$, for the graph tested. Lower values increase the per-iteration cost earlier in the search, while higher values lead to a larger number of iterations and an increase in wall time. 
These results show that the length-based pruning alone gives a 48x speed-up compared to a search with $r_l=0, r_e=0$ that just checks $L(p_e) \leq L_{max}$.
The additional sub-enumeration step brings the total speed-up to 423x thanks to an overall reduction in total explored paths by almost a factor of 270.

Additional speed-ups can be achieved by tuning $r_l, r_e$ to each combination of graph and $L_{max}$.
For large problems, the parameter $r_e$ can also be adjusted considering trade-offs between wall time and memory usage.
With multiple processors holding queues with $10^6$+ paths each, both local and cluster-based runs can saturate the RAM. Triggering the sub-enumeration earlier in the search can ease the memory requirements, at the cost of more expensive search iterations.

\section{Numerical Experiments}
\label{sec:results}

In this section, we present and discuss the numerical experiments that benchmark the enumerative algorithm and the selected MIP solvers for different objectives, path lengths, and parameter basis types and dimensions.
\Cref{subsec:problem} describes the details of the graph and domain, including the underlying PDEs used to generate the state field~(\Cref{subsec:pde}).
\Cref{subsec:des_space} uses a simple optimization result to briefly discuss some of the characteristics of the design space introduced by the graph formulation for OED problems.
Finally, the numerical results are discussed in \Cref{subsec:perf_comp}.

All numerical experiments in this section have been run on Argonne's General Computing Environment (GCE) Intel Xeon Gold 6130 CPUs with 192\,GB RAM and a 2.10\,GHz clock speed.

\subsection{Experiment Description}
\label{subsec:problem}

\begin{figure}[!hbtp]
\centering
% \hspace*{-2cm}
% trim={left bottom right top}
%trim={2.5cm 5cm 8.5cm 5cm},clip,
\includegraphics[trim={1cm 0.6cm 2.2cm 1cm},clip,width=.6\textwidth]{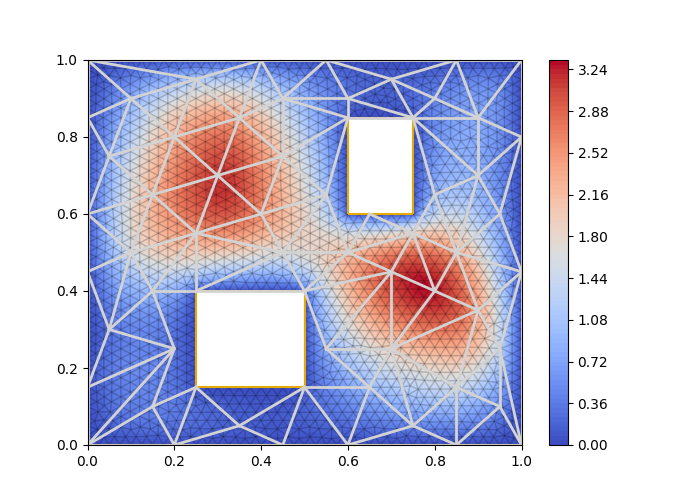}
\caption{Plot of the experiment domain (including the two obstacles, in white) highlighting the solution of the PDE \Cref{eq:advection-diffusion} and the graph that can be traversed by the sensor.}
\label{fig:fullfield_PDE}
\end{figure}

We perform our numerical experiments on a manually generated graph with 67 nodes, 158 edges, and two obstacles, shown in \Cref{fig:fullfield_PDE}.
We measure a state field obtained from the solution of an advection-diffusion PDE, detailed later in \Cref{subsec:pde}. This benchmark field has been used in \cite{aretz2025optimal,attia2022optimal,VillaPetraGhattas21}. All numerical PDE simulations have been reimplemented and solved in Firedrake~\cite{FiredrakeUserManual}. Due to the structure of the advection field and the diffusive behavior of the PDE, the final state field presents two concentrations in the upper-left and lower-right quadrants of the domain (as seen in \Cref{fig:fullfield_PDE}), regardless of the specific forcing terms on the RHS of the PDE. 

Measurements along each edge of the graph are computed before optimization to save computational time. For each underlying field, we perform 50 equally spaced measurements along each edge, evaluate the respective Fisher matrix $M_{ij}$~(\Cref{eq:Fisher}), and store the information in a database file.

The mesh and domain were generated using Gmsh \cite{geuzaine2009gmsh}, with an element size of approximately $h=0.01$. The domain includes two obstacles $\mathcal{O}_1$ in the bottom-left and $\mathcal{O}_2$ in the top-right quadrants. The domain specifications are as follows:
\begin{equation}
    [0,1]\times [0,1]\ \setminus
    \ \mathcal{O}_1 \cup \mathcal{O}_2
    \enskip\text{ with }
    \mathcal{O}_1 = [0.25,0.5]\times [0.15,0.4],
    \enskip
    \mathcal{O}_2 = [0.6,0.75]\times [0.6, 0.85].
\end{equation}
\Cref{subsec:perf_comp} reports the results of the experiment for a single graph over a range of $L_{max}$ and the full set of objectives in \Cref{subsec:obj}.
The following subsection details the PDE used in this study and the set of RHS parameters reconstructed through OED.

\subsubsection{PDE Field}
\label{subsec:pde}

The PDE field from~\cite{VillaPetraGhattas21} is the solution of the following advection-diffusion equation:
\begin{equation}
    -\alpha \Delta u - \beta \mathbf{v} \cdot \nabla u = m(x,y),
    \label{eq:advection-diffusion}
\end{equation}
representing the spread of a nominal pollutant in the air. We set $\alpha=0.01$ and $\beta = 0.1$ for all the numerical experiments in this section. We have verified that local P\'eclet numbers are less than 1 to ensure that there are no spurious oscillations in the numerical solutions. The system is solved using quadratic Lagrange finite elements.
The advection field is described in \Cref{appx:advection_field}.

We test GraphOPT and the MIP solvers on two sets of inverse problems that use two different sets of $m(x,y)$ in \eqref{eq:advection-diffusion}.
Following the previous works mentioned earlier in this section, the first set of RHS is composed of normal Gaussian distributions centered at locations $(x_i,y_i)$, $i=1,\dots, M$. We use two sets of Gaussian RHS, one with $M=5$ and another one with $M=20$. The parameters to be reconstructed in this case are the amplitudes of the Gaussian forcing terms $m_i$. The composite forcing term is defined as:
\begin{equation}
    m(x,y) := m_i\Phi_i(x,y) = m_ie^{-10^{-2}((x-x_i)^2 + (y - y_i)^2)^{1/2}}.
    \label{eq:gauss_RHS}
\end{equation}
The second set of basis functions for $m(x,y)$ is defined following the high-dimensional full-field reconstruction approach used in \cite[Sec. 5.5]{aretz2025optimal} and originally introduced in \cite{bui2013computational,cui2016scalable}.
To obtain the basis, we use the action of the PDE: 
\begin{equation}
   -\Delta w + 8 w = P_j(x)P_k(y).
    \label{eq:poisson_prior}
\end{equation}
To obtain this action, we solve the PDE~\eqref{eq:poisson_prior} using the first 100 Legendre polynomial bases $\{P_j(x)P_k(y), 0\leq j,k \leq 9\}$, shifted and scaled, as RHS. The standard Legendre polynomials on $[-1,1]$ are generated by
\begin{equation}
\begin{cases}
    \tilde{P}_0 (x) = 1 \\
    \tilde{P}_1 (x) = x \\
    
    (n+1)\tilde{P}_{n+1}(x) = (2n+1)x \tilde{P}_n(x) - n \tilde{P}_{n-1}(x), & n\geq 1.
    \end{cases}
    \label{eq:leg}
\end{equation}
These are solved using second-degree Lagrange finite elements. 
Then, to normalize to $[0,1]\times [0,1]$, we take:
\begin{equation}
P_n(x) = (2n + 1)^{1/2} \tilde{P}_{n}(2x - 1).
\label{eq:Legendre_RHS}
\end{equation}
This normalization ensures that the basis functions have unit $L^2$-norm on the domain.
We then obtain $\boldsymbol{w}^{100}=[w_1, \cdots, w_{100}]$, where:
\begin{align*}
    -\Delta w_1 + 8 w_1 &= P_0(x)P_0(y)\\
    &\cdots \\
    -\Delta w_i + 8 w_i &= P_j(x)P_k(y) \quad \text{ with } 10j+k = i,\quad 0\le j,k \le 9\\
    &\cdots \\
    -\Delta w_{100} + 8 w_{100} &= P_{9}(x)P_{9}(y)
\end{align*}
A principal component analysis (PCA) is then performed on the 100 solutions of \Cref{eq:poisson_prior} $\boldsymbol{w}^{100}$ to reduce the space dimension to a more tractable size:
\begin{equation}
\text{PCA}(\boldsymbol{w}^{100}) = \left[\Phi^{\text{PCA}}_0, \cdots, \Phi^{\text{PCA}}_{100}\right].
\end{equation}
Finally, the first $M$ PCA bases are used as RHS in \Cref{eq:advection-diffusion}:
\begin{equation}
    m(x,y) := m_i\Phi^{\text{PCA}}_i(x,y)
    \label{eq:PCA_RHS}
\end{equation}
In the following section, we use $M=[5,10,20,40]$, noting that, for this particular setup, the PCA shows that the first 5 bases already contain 96\% of the original basis information (also called ``energy'') and the first 10 more than 99\%.

Note that the entire OED process presented in \Cref{sec:problem_formulation} and the different optimization approaches illustrated in \Cref{sec:algorithm} are PDE-agnostic. We selected the two types of PDE RHS to be consistent with previous literature and to test the solvers over different problems with different $\Sigma_{\post}$ structures. The software we developed can perform OED for arbitrary domains as long as the user provides 1) a graph consistent with the features described in \Cref{subsec:graph} and 2) a function to perform measurements over a PDE field (or extract the corresponding information from a database).

\subsection{Optimal Experimental Design Space Characteristics}
\label{subsec:des_space}

Before presenting numerical experiments, we briefly discuss the characteristics of the combinatorial OED design space using an example problem with the Gaussian $m(x,y)$~\eqref{eq:gauss_RHS}, $M=5$, and $L_{max}=25$.

\begin{figure}[!hbtp]
\hspace*{-1cm}
\begin{subfigure}[b]{.5\textwidth}
    \centering
\includegraphics[width=1.15\textwidth]{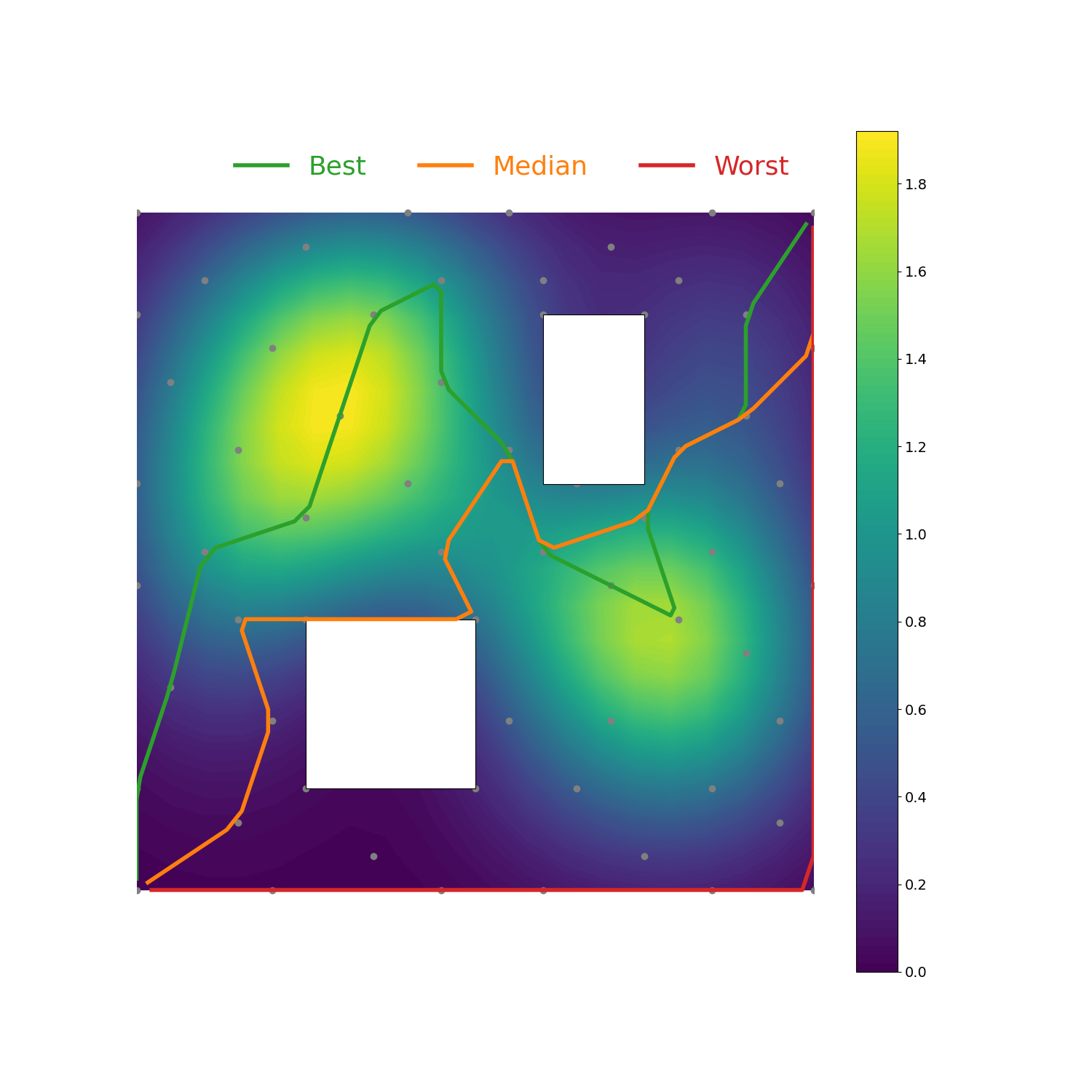}
    \caption{}
    \label{fig:paths}
\end{subfigure}
\hfill
\hspace*{-1cm}
\begin{subfigure}[b]{.5\textwidth}
\includegraphics[width=1.15\textwidth]{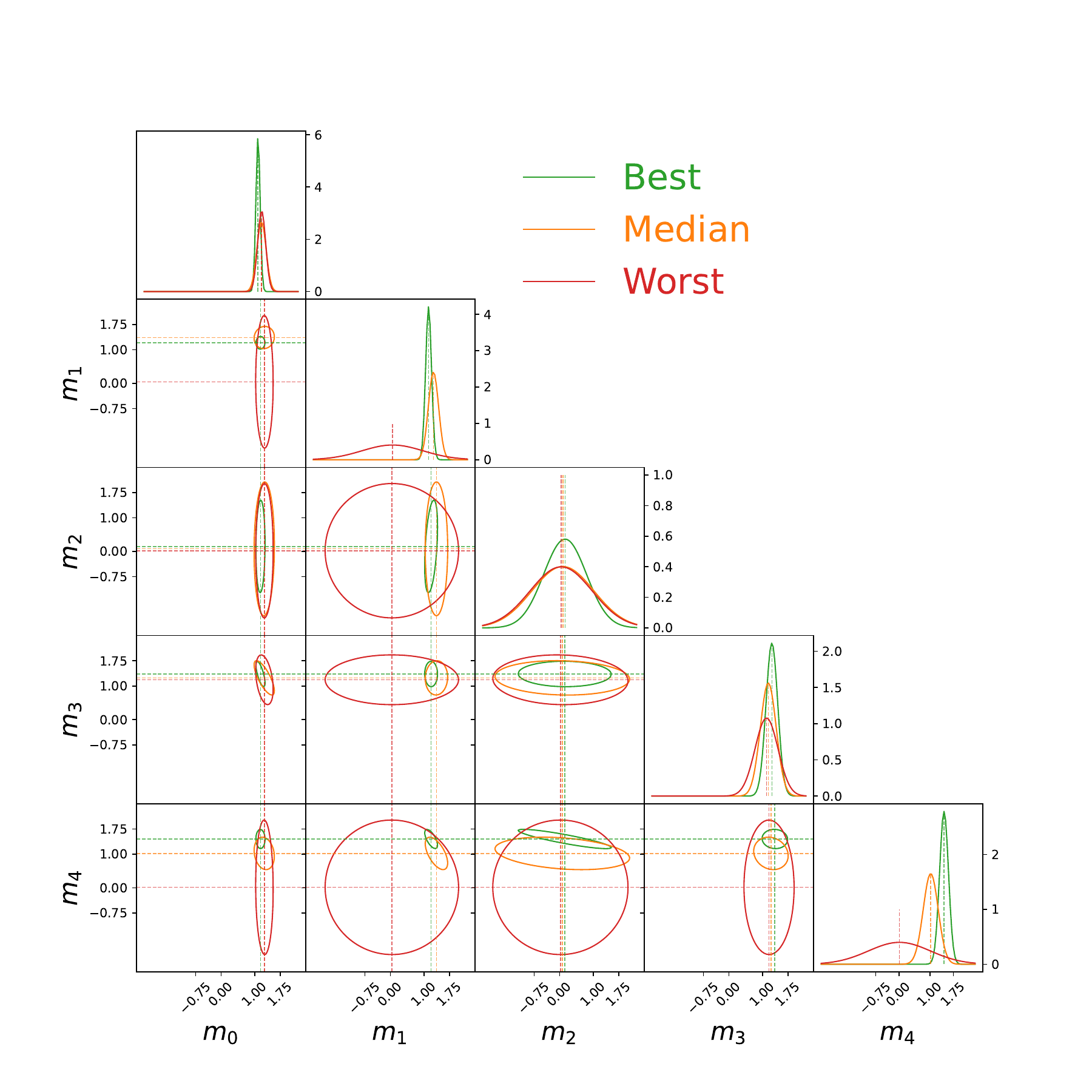}
    \caption{}
    \label{fig:corner_plot}
\end{subfigure}
\caption{(a) Best, median, and worst paths for an OED problem with $M=5,\text{ }L_{max}=25$. These cases correspond to the three vertical lines shown in Figure \ref{fig:histogram}. (b) Staircase plot displaying the reduction in posterior uncertainty due to optimal path selection for a subset of the parameters. The three cases are the same as in Figure \ref{fig:paths}.}
\label{fig:path+corner}
\end{figure}

We run GraphOPT and store all of the approximately 7.2 million feasible complete paths, sorted by their objective function value.
\Cref{fig:paths} shows the optimal (green), worst (red), and median (orange) paths from the list of complete paths.
We observe that the best path measures both field concentrations in the top-left and bottom-right parts of the domain, while the median path crosses the field close to the diagonal, completely missing the top-left part of the domain.
The red path is evidently the worst, as it goes along the boundary of the domain, avoiding the areas of interest.

The impact on parameter estimation under uncertainty for the three different paths is shown in the ``staircase plot'' in \Cref{fig:corner_plot}. In this figure, the off-diagonal subplots display the posterior uncertainties projected onto all pairs of model parameters $(m_j,m_k)$. The plots along the diagonal show the 1D posterior density projected onto the corresponding parameter $m_k$. The three posterior covariances displayed correspond to the paths in \Cref{fig:paths}. We observe that the size of the uncertainty ellipsoid for the optimal path is much smaller than for the other suboptimal paths.

\begin{figure}[!hbtp]
\centering
% \hspace*{-2cm}
\includegraphics[width=\textwidth]{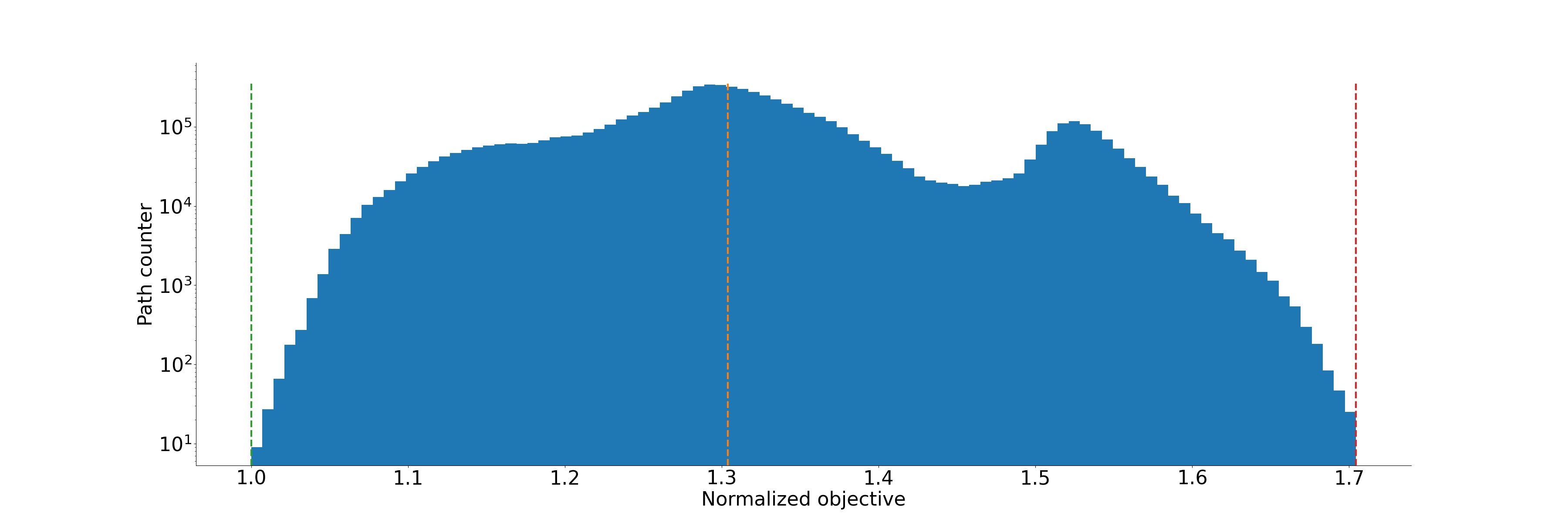}
    \caption{Histogram of objective values for the reference graph and measurement field test case. The best case (lowest objective value, green line), worst case (highest objective value, red line), and the median case (orange line) are indicated by the vertical lines, and correspond to the cases displayed in Figure \ref{fig:path+corner}.}
\label{fig:histogram}
\end{figure}

The distribution of objective function values (normalized with respect to the optimal solution) for the set of 7.2 million paths is shown in the histogram in \Cref{fig:histogram}.
The distribution is bimodal, with one peak showing a concentration of paths with an objective 30\% worse than the optimum, and another one for paths more than 50\% worse than the optimum. The tail bin that contains the optimal path has tens of paths, while the largest bin contains hundreds of thousands of complete paths.

Given the distribution of path ``quality'' shown in \Cref{fig:histogram} and the impact of picking a suboptimal path seen in \Cref{fig:corner_plot}, it is clear that randomized approaches are unlikely to provide good experimental designs.
In \Cref{subsec:perf_comp}, we show that for the kind of graph-based path OED problems we investigate, both our efficient enumerative search algorithm and MIP solvers can find the globally optimal path with tractable computational wall time.

\subsection{MIP vs GraphOPT Performance Comparison}
\label{subsec:perf_comp}

In this section, we report the results of four sets of numerical experiments comparing GraphOPT and our MIP approach using three well-known MINLP solvers. The results are presented in \Cref{tab:perf_comp_gauss,tab:perf_comp_PCA,tab:perf_comp_PCA_length,tab:MEopt_comp}.

The three MINLP solvers used are Minotaur, Bonmin, and Gurobi. Minotaur is an open-source toolkit for mixed-integer nonlinear optimization
\cite{mahajan2021minotaur}. We use its NLP-based branch-and-bound solver, \texttt{mbnb}, with filterSQP as the continuous subproblem solver. At each node, filterSQP solves the continuous relaxation using a trust-region sequential quadratic programming method. \texttt{mbnb} manages branching on fractional integer variables, incumbent updates, and pruning (implicitly assuming that each node is solved to global optimality).

The second solver, Bonmin, is also an open-source MINLP solver that provides several branch-and-bound and outer-approximation (OA) algorithms \cite{bonami2008algorithmic}. We use \texttt{B-QG}, its implementation of the Quesada--Grossmann LP/NLP-based branch-and-cut method \cite{quesada1992lp}. This algorithm is a single-tree method that progressively strengthens a mixed-integer linear relaxation with outer-approximation cuts derived from nonlinear subproblems. The nonlinear subproblems are solved using IPOPT, while a MILP solver manages the mixed-integer branch-and-cut search. Note that while the other MIP solvers use the problem formulation with the factorization-based constraints discussed in \Cref{subsubsec:Cholesky}, Bonmin uses a user-defined function that returns the objective function values and their derivatives with respect to the edge design variables (see \Cref{appx:Dopt_gradients,appx:Aopt_gradients}), i.e., it solves the implicit formulation~\eqref{eq:MIP_problem}. This approach preserves the convexity of the objective function discussed in \Cref{appx:covx_proofs}, making the solver a globally convergent approach.

Finally, we use Gurobi's spatial branch-and-bound framework, which constructs and refines linear outer approximations of the nonlinear relations \cite{gurobi2026nonlinear}. The method combines branching on binary path variables with domain partitioning of the continuous auxiliary variables, introduced to model the nonconvex expressions in the factorization. Gurobi makes use of advanced cutting plane, bound tightening, and primal heuristic techniques.
Feasible incumbents and relaxation bounds provide upper and lower bounds, respectively, enabling global-optimality certification when the prescribed gap tolerance is satisfied. Because Gurobi branches on both the integer variables and the nonconvex expressions, it returns globally optimal solutions.
All solvers are interfaced through a common set of Python scripts and leverage the same software infrastructure for field measurement and graph setup.

\subsubsection{Comparison Results}

The first three tables compare the final objective value, optimization wall time, and number of created and visited nodes for the three MIP solvers and GraphOPT. The ``nodes'' we refer to in these tables are not the graph vertices but the nodes of the search tree. These nodes correspond to the evaluated path candidates for GraphOPT. The results for ``GraphOPT-16'' indicate optimizations on 16 CPU cores. We do not benchmark optimizations with more CPUs to keep the comparison fair with the MIP solvers, which run on a single processor or have limited parallelization capabilities. For practical purposes, we set a time limit of 4 hours for all the optimization runs. Some solvers might find the optimal solution in less than 4 hours, but still fail to complete the tree exploration within the time limit.

For the final \Cref{tab:MEopt_comp}, we only compare GraphOPT-16 and Gurobi optimizations using the ME-objective~\eqref{eq:MEoptimality}. Due to the nonconvexity of the chosen objective function, we restrict the comparison to the two solvers that guarantee global optimality. Moreover, Gurobi and the multiprocessor GraphOPT are consistently the fastest optimizers throughout this section, so restricting the optimizer selection does not limit the insights gained through this set of experiments.

\Cref{tab:perf_comp_gauss} compares the optimizers' performance for OED with D- and A-optimality~\eqref{eq:Doptimality},~\eqref{eq:Aoptimality}, using the Gaussian $m(x,y)$~\eqref{eq:gauss_RHS} as inference parameters and $M=\{5,20\}$.

\begin{table}[h!]
\centering
\makebox[\textwidth][c]{%
\begin{tabular}{cclrrrrrrr} 
\hline
 M & Obj & Optimizer & $\Psi$ & wall time [s] & Visited nodes & Created nodes & Cuts &nvar & nlin/nnln\\ [0.5ex] 
 \hline
 \multirow{14}{*}{\textbf{5}}& \multirow{7}{*}{\textbf{$\Psi_D$}} & GraphOPT & -21.22 & 1020 & 7606031&7606031 &&\multirow{2.5}{*}{158} & \multirow{2.5}{*}{1/0}\\
  \cmidrule{3-7}
 & & GraphOPT-16 & -21.22 & 72 & 7606031&7606031 && \\
 \cmidrule{3-10}
 & & Minotaur-BB & -21.22 & 490 & 76677 & 121875 && 398 & 514/15\\
 \cmidrule{3-10}
 & &Bonmin-QG & -21.22 & 4386 & 974424 & 984368 & 36 & 383 & 514/0\\
 \cmidrule{3-10}
 & &Gurobi-SBB & -21.22 & 50 & 14889 & 14906 && 403 & 514/20\\
 \cmidrule{2-10}
 & \multirow{7}{*}{\textbf{$\Psi_A$}}& GraphOPT & 0.32 & 1329 & 7606031&7606031 &&\multirow{2.5}{*}{158} & \multirow{2.5}{*}{1/0}\\
 \cmidrule{3-7}
 & & GraphOPT-16 & 0.32 & 98 & 7606031&7606031 &&\\
 \cmidrule{3-10}
 & & Minotaur-BB & 0.32 & 2661 & 338998 & 536845 && 413 & 514/30 \\
 \cmidrule{3-10}
 & &Bonmin-QG & 0.32 & Timeout & 2734649 & 2764286& 91 & 383 & 514/0\\
 \cmidrule{3-10}
 & & Gurobi-SBB & 0.32 & Timeout & 10896654 & 11979628 && 413 & 514/30 \\
 \cmidrule{1-10}
 \multirow{14}{*}{\textbf{20}} & \multirow{7}{*}{\textbf{$\Psi_D$}}& GraphOPT & -39.55 & 1104 & 7606031&7606031 &&\multirow{2.5}{*}{158} & \multirow{2.5}{*}{1/0}\\
 \cmidrule{3-7}
 & & GraphOPT-16 & -39.55 & 100 & 7606031&7606031 &&\\
 \cmidrule{3-10}
 & & Minotaur-BB & - & Timeout & 81770 & 157907 && 593 & 514/210\\
 \cmidrule{3-10}
 & &Bonmin-QG & -39.20 & Timeout & 1626414 & 1673867 & 73 & 383 & 514/0\\
 \cmidrule{3-10}
 & &Gurobi-SBB & -39.55 & Timeout & 123825 & 178390 && 613 & 514/230 \\
 \cmidrule{2-10}
 & \multirow{7}{*}{\textbf{$\Psi_A$}} & GraphOPT & 10.37 & 1535 & 7606031&7606031 &&\multirow{2.5}{*}{158} & \multirow{2.5}{*}{1/0}\\
 \cmidrule{3-7}
 & & GraphOPT-16 & 10.37 & 134 & 7606031&7606031 &&\\
 \cmidrule{3-10}
 & & Minotaur-BB & - & Timeout & 4742 & 8643 && 803 & 514/420\\
 \cmidrule{3-10}
 & & Bonmin-QG & 10.79 & Timeout & 1309249 & 1321579 & 100 & 383 & 514/0\\
 \cmidrule{3-10}
 & &Gurobi-SBB & 10.57 & Timeout & 6328 & 8036 && 803 & 514/420 \\
 \hline
\end{tabular}
}
\caption{Performance comparison for GraphOPT and MIP solvers for the Gaussian $m(x,y)$~\eqref{eq:gauss_RHS}, $L_{max}=25$. We list separately the search-tree nodes created and those actually visited (evaluated) by each solver. ``Cuts'' refers to the total number of OA cuts generated by Bonmin. \textit{nvar}: number of design variables; \textit{nlin/nnln}: number of linear/nonlinear constraints respectively.}
\label{tab:perf_comp_gauss}
\end{table}
GraphOPT shows consistent performance for all combinations of objective function and number of parameters, completing the optimizations well within the time limit. The combinatorial formulation in \Cref{subsec:combopt} only constrains the path length, making GraphOPT less sensitive to the size of the parameter space compared to MIP problems.
The $\Psi_D$-based optimizations show marginal wall time variations with the increasing number of parameters.
Using $\Psi_A$ as the objective leads to computational wall time increases of approximately 30\% for $M=5$ and 39\% for $M=20$ compared to the corresponding runs with $\Psi_D$, despite the same number of paths evaluated. This suggests that the $\Psi_A$ objective, which includes a factorization to obtain $\Sigma_{\post}$ from~\eqref{eq:Hessian}, increases the computational cost, with a larger time penalty as $M$ increases.
GraphOPT's parallelization capabilities enable speed-ups between 11x and 14x. The ideal 16x speed-up is likely limited by parallel synchronization delays.
GraphOPT consistently evaluates the largest number of search-tree nodes among all the evaluated solvers. Only Gurobi for the $\Psi_A, M=5$ case evaluates a number of tree nodes comparable to GraphOPT, but the MIP solver times out. Our algorithm compensates for the larger number of evaluations with a lower per-iteration cost than MIP solvers.

Minotaur outperforms GraphOPT when $M=5$. However, with $M=20$, Minotaur hits the 4-hour time limit regardless of the objective function.
A higher parameter dimension leads to larger continuous subproblems at each branch-and-bound node. The log-D formulation introduces $M(M+1)/2$ Cholesky auxiliary variables ($LL^\top=H(\mathbf y)$, see \eqref{eq:chol_diag}~\eqref{eq:chol_offdiag}), increasing the number of additional variables and constraints from 15 ($M=5$) to 210 ($M=20$). The A-optimality formulation introduces $M(M+1)/2$ inverse-factor variables from $LL^\top=H(\mathbf y)$ and the additional bilinear relations ($LZ=I$)~\eqref{eq:A_cholesky_Zinverse}. This results in a total of $M(M+1)$ auxiliary variables, increasing from 30 to 420. These equality constraints make the expanded formulations nonconvex, although the reduced A- and log-D objectives remain convex in the relaxed path variables. As $M$ grows, the larger systems of coupled nonconvex constraints become more challenging for \texttt{filterSQP} to solve at each node. This is reflected in a per-iteration cost increase for both log-D-optimality ($M=5:490/76677\approx6\,ms$ per iteration vs. $M=20 : 14400/81770\approx~176\,$ms per iteration) and A-optimality ($M=5 : 2661/338998\approx~8\,$ms per iteration vs. $M=20 : 14400/4742\approx~3037\,$ms per iteration).
The robustness of the node-relaxation solutions used by Minotaur's \texttt{mbnb}, which is designed for convex MINLPs, was also affected, as we observed multiple cases reporting root-node infeasibility termination for log-D-optimality and inconsistent parent-child relaxation values with no accepted incumbent for A-optimality.

Bonmin emerges as the worst-performing solver for this benchmark, regardless of the objective function and number of parameters. The per-iteration computational cost never exceeds 11 ms, despite the use of a user-defined callback function to evaluate the objective. However, the Quesada--Grossmann algorithm fathoms a small fraction of the overall created nodes, leading to the highest average number of visited nodes among MIP solvers. The absence of nonlinear constraints \eqref{eq:chol_diag}~\eqref{eq:chol_offdiag}~\eqref{eq:A_cholesky_Zinverse} preserves the convexity of the objective function for the node-relaxation problems and guarantees global convergence. However, the combination of outer-approximation cuts with the linear solver does not prove to be an efficient strategy for this kind of problem.

Gurobi shows inconsistent behavior for this set of numerical experiments. For the $\Psi_D, M=5$ case, Gurobi is the fastest algorithm, beating both the multiprocessor GraphOPT runs and Minotaur. This is due to both the low number of created and visited nodes, and a 3\,ms average cost per iteration. Note that the solver implementation enables the parallelization of at least part of the optimization subroutines~\cite{gurobi2026nonlinear}, reducing the optimization wall time much as multiprocessor GraphOPT does.
However, Gurobi's performance drops when switching to either $M=20$ or $\Psi_A$. For the $M=5, \Psi_A$ case, the per-iteration time is just above 1\,ms, but the number of visited nodes increases by more than 700x compared to the equivalent $\Psi_D$ case, indicating that the search algorithm struggles to converge to the global minimum. Conversely, for $M=20$, the per-iteration cost increases by a factor of 10 and 100 for log-D and A-optimality, respectively, likely explained by the same increase in the number of nonlinear constraints \eqref{eq:chol_diag}~\eqref{eq:chol_offdiag}~\eqref{eq:A_cholesky_Zinverse} that also affects Minotaur.
The performance drop might also be because Gurobi treats bilinear constraints as nonconvex. Because branching occurs on all nonconvex expressions, an increase in bilinear constraints leads to a large increase in branch-and-bound nodes.
Note that Gurobi uses $M$ more variables and nonlinear constraints for the $\Psi_D$ cases because it solves a problem that includes the additional slack variables from~\eqref{eq:Dopt_slackvar_cons}.

The results in \Cref{tab:perf_comp_gauss} highlight that for $M=5$ all solvers, including the timed-out Bonmin and Gurobi for the A-optimality cases, have identified the same globally optimal path. With $M=20$, the optimization time for Bonmin and Gurobi (the latter only for A-optimality) increases to the point that, after 4 hours, not only has the optimization not completed, but the search is still relatively far from the optimal solution. Minotaur does not return any primal bound before termination.

\begin{table}[h!]
\centering
\makebox[\textwidth][c]{%
\begin{tabular}{clrrrrrrr} 
\hline
 M & Optimizer & $\Psi$ & wall time [s] & Visited nodes & Created nodes & Cuts & nvar & nlin/nnln\\ [0.5ex] 
 \hline
 \multirow{7}{*}{\textbf{5}} & GraphOPT & -14.05 & 989 & 7606031&7606031 &&\multirow{2.5}{*}{158} & \multirow{2.5}{*}{1/0}\\
 \cmidrule{3-6}
  & GraphOPT-16 & -14.05 & 75 & 7606031&7606031 &&\\
 \cmidrule{3-9}
  & Minotaur-BB & -14.05 & 625 & 96348 & 163649 && 398 & 514/15\\
 \cmidrule{3-9}
  &Bonmin-QG & -14.05 & 1087 & 238402 & 242938 & 12 & 383 & 514/0\\
 \cmidrule{3-9}
  &Gurobi-SBB & -14.05 & 45 & 22556 & 22556 && 403 & 514/20 \\
 \cmidrule{1-9}
 \multirow{7}{*}{\textbf{10}} & GraphOPT & -19.32 & 967 & 7606031&7606031 &&\multirow{2.5}{*}{158} & \multirow{2.5}{*}{1/0}\\
 \cmidrule{3-6}
  & GraphOPT-16 & -19.32 & 80 & 7606031&7606031 &&\\
 \cmidrule{3-9}
   & Minotaur-BB & -19.32 & 7129 & 354809 & 632037&& 438 &514/55\\
 \cmidrule{3-9}
  &Bonmin-QG & -19.32 & 5330 & 906223 & 930202 & 21 & 383 &514/0\\
 \cmidrule{3-9}
  &Gurobi-SBB & -19.32 & 1691 &427258 & 427258 && 448 & 514/65\\
 \cmidrule{1-9}
 \multirow{7}{*}{\textbf{20}} & GraphOPT & -21.71 & 1451 & 7606031&7606031 &&\multirow{2.5}{*}{158} & \multirow{2.5}{*}{1/0}\\
 \cmidrule{3-6}
  & GraphOPT-16 & -21.71 & 96 & 7606031 & 7606031\\
 \cmidrule{3-9}
  & Minotaur-BB & - & Timeout & 103861 & 191629 && 593 &514/210\\
 \cmidrule{3-9}
  &Bonmin-QG & -21.71 & Timeout & 2788579 & 2893870& 81 & 383 &514/0\\
 \cmidrule{3-9}
  &Gurobi-SBB & -21.71 & Timeout & 215380 & 292860 && 613 & 514/230\\
 \cmidrule{1-9}
 \multirow{7}{*}{\textbf{40}} & GraphOPT & -22.75 & 1514 & 7606031&7606031 &&\multirow{2.5}{*}{158} & \multirow{2.5}{*}{1/0}\\
 \cmidrule{3-6}
  & GraphOPT-16 & -22.75 & 120 & 7606031 & 7606031\\
 \cmidrule{3-9}
  & Minotaur-BB & - & Timeout & 5668 & 11141&& 1203 &514/820\\
 \cmidrule{3-9}
  &Bonmin-QG & -22.75 & Timeout & 3254234 & 3303055 & 80 & 383 &514/0 \\
 \cmidrule{3-9}
  &Gurobi-SBB & -22.19 & Timeout & 4621 & 6380 && 1243 & 514/860 \\
 \hline
\end{tabular}
}
\caption{Performance comparison for GraphOPT and MIP solvers for the PCA-based $m(x,y)$~\eqref{eq:PCA_RHS}, $L_{max}=25$. We list separately the search-tree nodes created and those actually visited (evaluated) by each solver. ``Cuts'' refers to the total number of OA cuts generated by Bonmin. \textit{nvar}: number of design variables; \textit{nlin/nnln}: number of linear/nonlinear constraints respectively.}
\label{tab:perf_comp_PCA}
\end{table}

Our observations on the poor scalability of MIP solvers with $M$ are reinforced in \Cref{tab:perf_comp_PCA}, where we increase $M$ for the same log-D objective and $L_{max}$. We use the PCA-based $m(x,y)$~\eqref{eq:PCA_RHS} to ensure that the optimal path converges as we add more and more bases from the decomposition, as opposed to the changes in the optimal path as more randomly placed Gaussian $m(x,y)$ are added to the RHS of \eqref{eq:advection-diffusion}.

GraphOPT shows a comparable wall time to the previous set of experiments in \Cref{tab:perf_comp_gauss}, with an increase for $M \geq 20$, likely related to the more expensive objective function evaluations.
At the same time, the MIP solvers' wall times increase by a factor of between 5 (Bonmin) and 37 (Gurobi) when we double the number of parameters from $M=5$ to $M=10$. Bonmin has the lowest sensitivity to parameter size, likely due to the lack of additional nonlinear constraints. As seen in the previous case, none of the MIP solvers completes the optimization within the time limit for $M\geq20$.
This benchmark proves that an enumerative search like the one implemented in GraphOPT is the only viable approach for graph-based path OED with more than 10 parameters to infer.
\begin{table}[h!]
\centering
\makebox[\textwidth][c]{%
\begin{tabular}{clrrrrrrr} 
\hline
 $L_{max}$ & Optimizer & $\Psi$ & wall time [s] & Visited nodes & Created nodes& Cuts& nvar & nlin/nnln\\ [0.5ex] % visited/created 
 \hline
 \multirow{7}{*}{\textbf{25}} & GraphOPT & -14.05 & 989 & 7606031&7606031&&\multirow{2.5}{*}{158} & \multirow{2.5}{*}{1/0}\\
 \cmidrule{3-6}
  & GraphOPT-16 & -14.05 & 75 & 7606031&7606031&&\\
 \cmidrule{3-9}
  & Minotaur-BB & -14.05 & 625 & 96348 & 163649 && 398 & 514/15\\
 \cmidrule{3-9}
  &Bonmin-QG & -14.05 & 1087 & 238402 & 242938 & 12 & 383 & 514/0\\
 \cmidrule{3-9}
  &Gurobi-SBB & -14.05 & 45 & 22556 & 22556 && 403 & 514/20 \\
 \cmidrule{1-9}
 \multirow{7}{*}{\textbf{30}} & GraphOPT & -15.38 & Timeout & 234301289&234301289 &&\multirow{2.5}{*}{158} & \multirow{2.5}{*}{1/0}\\
 \cmidrule{3-6}
  & GraphOPT-16 & -15.46 & 2862 & 279664447&279664447&&\\
 \cmidrule{3-9}
   & Minotaur-BB & -15.46 & 234 & 32162 & 58593&& 398 & 514/15\\
 \cmidrule{3-9}
  &Bonmin-QG & -15.46 & 180 & 33943 & 34188& 3 & 383 & 514/0\\
 \cmidrule{3-9}
  &Gurobi-SBB & -15.46 & 44 & 16506 & 16522 && 403 & 514/20 \\
 \cmidrule{1-9}
 \multirow{7}{*}{\textbf{35}} & GraphOPT & -16.16 & Timeout & 319363965&319363965&&\multirow{2.5}{*}{158} & \multirow{2.5}{*}{1/0}\\
 \cmidrule{3-6}
  & GraphOPT-16 & -16.21 & Timeout & 1248528057&1248528057&& \\
 \cmidrule{3-9}
  & Minotaur-BB & -16.27 & 267 & 36467 & 66589 && 398 & 514/15\\
 \cmidrule{3-9}
  &Bonmin-QG & -16.27 & 408 & 55124 & 55290& 9 & 383 & 514/0\\
 \cmidrule{3-9}
  &Gurobi-SBB & -16.27 & 52 & 22927 & 22927 && 403 & 514/20\\
 \cmidrule{1-9}
 \multirow{7}{*}{\textbf{40}} & GraphOPT & -15.58 & Timeout & 51135094&51135094&&\multirow{2.5}{*}{158} & \multirow{2.5}{*}{1/0}\\
 \cmidrule{3-6}
  & GraphOPT-16 & -16.82 & Timeout & 824537411&824537411&& \\
 \cmidrule{3-9}
  & Minotaur-BB & -16.87 & 704 & 95068 & 175987&& 398 & 514/15\\
 \cmidrule{3-9}
  &Bonmin-QG & -16.87 & 547 & 75301 & 75618 & 18 & 383 & 514/0\\
 \cmidrule{3-9}
  &Gurobi-SBB & -16.87 & 57 & 23217 & 23244 && 403 & 514/20 \\
 \hline
\end{tabular}
}
\caption{Performance comparison for GraphOPT and MIP solvers for the PCA-based $m(x,y)$~\eqref{eq:PCA_RHS}, $M=5$. We list separately the search-tree nodes created and those actually visited (evaluated) by each solver. ``Cuts'' refers to the total number of OA cuts generated by Bonmin. \textit{nvar}: number of design variables; \textit{nlin/nnln}: number of linear/nonlinear constraints respectively.}
\label{tab:perf_comp_PCA_length}
\end{table}

\Cref{tab:perf_comp_PCA_length} highlights the main weakness of GraphOPT compared to MIP solvers. In this experiment, we look at the solver scalability with increasing $L_{max}$ for a fixed objective and number of parameters to infer ($M=5$).
For any case with $L_{max} \geq 30$, GraphOPT exceeds the 4-hour time limit on a single processor. The multiprocessor case, which still takes more than 1 hour when $L_{max}=30$, shows that GraphOPT has to evaluate almost 280 million paths to complete the search. For $L_{max} = 35$, the multiprocessor run shows that more than 1.2 billion paths have been evaluated in four hours. This also suggests that the solver could run into RAM issues as the number of stored candidate paths increases. The scalability study in \Cref{fig:parallel_LCRC} suggests that likely hundreds of processors would be needed for GraphOPT to converge within hours for $L_{max} \geq 35$.
Conversely, the MIP solvers create fewer than 10$^{6}$ nodes even for the largest $L_{max}$, showing constant---if not decreasing---optimization wall time with increasing length constraint. This is likely because, for a fixed graph, the number of feasible complete paths starts to decrease with increasing length. Because of the nature of the objective function, a longer path generally implies lower objective values, meaning that the MIP solvers can quickly find a good primal bound on a long path and prune a large number of search tree nodes early in the optimization.
\begin{table}[h!]
\centering
\begin{tabular}{clrrrrrr} 
\hline
 M & Optimizer & $\Psi$ & wall time [s] & Visited nodes & Created nodes& nvar & nlin/nnln\\ [0.5ex] 
 \cmidrule{1-8}
 \multirow{2.5}{*}{\textbf{2}}& GraphOPT-16 & 1.01 & 69 & 7606031 & 7606031 & 158 & 1/0 \\
 \cmidrule{2-8}
 & Gurobi & 1.01 & 2780 & 27794582 & 27794582 & 394 & 515/11 \\
 \cmidrule{1-8}
 \multirow{2.5}{*}{\textbf{4}}& GraphOPT-16 & 4.02 & 72 & 7606031 & 7606031& 158 & 1/0 \\
 \cmidrule{2-8}
 & Gurobi & 5.25 & Timeout & 32744293 & 44791833 & 420 & 517/37\\
 \cmidrule{1-8}
 \multirow{2.5}{*}{\textbf{8}}& GraphOPT-16 & 10.52 & 79 & 7606031 & 7606031 & 158 & 1/0 \\
 \cmidrule{2-8}
 & Gurobi & 10.53 & Timeout & 3482470 & 5399150 & 520 & 521/137 \\
 \cmidrule{1-8}
\end{tabular}
\caption{Performance comparison for GraphOPT and Gurobi for the nonconvex $\Psi_{ME}$ objective, PCA-based $m(x,y)$~\eqref{eq:PCA_RHS}, $L_{max}=25$. We list separately the search-tree nodes created and those actually visited (evaluated) by each solver. \textit{nvar}: number of design variables; \textit{nlin/nnln}: number of linear/nonlinear constraints respectively.}
\label{tab:MEopt_comp}
\end{table}

Finally, in \Cref{tab:MEopt_comp}, we compare the performance of the two global optimizers, (multiprocessor) GraphOPT and Gurobi, to perform OED with a nonconvex ME objective.
GraphOPT's enumerative approach does not rely on any assumption about the convexity of the objective, and the combinatorial search strategy is the same regardless of the type of objective function. For this reason, the optimization time for multiprocessor GraphOPT is consistent with the results shown in the rest of this section.
In contrast, Gurobi's spatial branch-and-bound algorithm struggles even when $M=2$, compared to the cases with $\Psi_A$ and $\Psi_D$ shown earlier in this section. In this case, Gurobi takes more than 45 minutes to explore more than 27 million nodes, 3.6 times more than GraphOPT's combinatorial search. For any larger set of parameters, Gurobi fails to converge within the time limit.
These results suggest that our enumerative approach is the only practical optimization approach for graph-based path OED when using a nonconvex objective function.

\section{Conclusions}
\label{sec:conclusions}

We present a graph-based approach for the optimal experimental design of a sensor path. This approach turns the path optimization into a mixed-integer combinatorial problem. At the same time, it allows us to identify the globally optimal path in an otherwise highly nonlinear and nonconvex design space, in contrast to continuous trajectory methods. The study is limited to linear inverse problems and steady-state PDEs to keep the computational cost tractable, while remaining relevant for a wide range of practical applications.

We focus on two optimization approaches used to solve the OED problem throughout the paper.
On the one hand, we develop an efficient enumerative algorithm for OED over a graph (GraphOPT),
embedded in an objective- and PDE-agnostic workflow, that uses length-based pruning based on Dijkstra's algorithm and a sub-enumeration approach to reduce the computational cost by a factor of more than 400 compared to a naive full enumeration. The algorithm is embarrassingly parallel and scales well to more than 2000 CPUs, depending on the combinatorial problem size.
On the other hand, we reformulate the problem so that it can be solved with publicly available MIP solvers. The objective function itself can be evaluated through an external function that solves the eigenvalue problem implicitly. Crucially, we propose an explicit reformulation of the problem where the implicit eigenvalue problem is replaced by a set of bilinear and quadratic constraints representing the necessary matrix factorizations. Surprisingly, despite the addition of these nonconvex constraints, the MIP solvers converge to the same globally optimal path identified by the enumerative algorithm, when the optimizations do not time out.

We present a set of numerical experiments to benchmark the computational cost of GraphOPT and MIP solvers on problems with different combinatorial complexities and parameter space sizes $M$. GraphOPT shows low sensitivity to the number of inferred parameters compared to the MIP solvers, as the objective function evaluations are the only operations that scale with the number of parameters. However, the multiprocessor GraphOPT-based optimizations in our benchmark rapidly become intractable with longer path length constraints and increasing combinatorial complexity, exceeding the 4-hour time limit.
Conversely, the length constraint has minimal effects on the computational cost of MIP-based optimization. However, increasing the size of the parameter space to $M=20$ or more extends the optimization beyond 4 hours. This is due either to shortcomings in the outer approximation approach (Bonmin) or the increasingly large set of algebraic nonlinear constraints for matrix factorization (for Minotaur and Gurobi), which makes each node relaxation problem more expensive to solve. When using the nonconvex ME-optimality criterion, Gurobi's spatial branch-and-bound struggles to converge within the time limit for $M\geq4$, while GraphOPT performance remains comparable to the other log-D and A-optimality runs. As an interesting side result, we observe that the minimization of the condition number, so-called ME-optimality in OED, behaves increasingly like a convex function as the dimension of the parameter space increases.
Overall, MIP solvers are more efficient for small $M$ and a large combinatorial space due to long paths, while GraphOPT has a substantial advantage for large $M$ or nonconvex problems.

To address GraphOPT's limitations with combinatorial search complexity, a ``multi-grid'' approach could be used to solve a sequence of optimizations with a tractable number of path candidates, rather than a large problem with billions of combinations. Moreover, the sub-enumeration step could be replaced with other deterministic (e.g., node relaxation) or heuristic approaches (e.g., random sub-path sampling) to make GraphOPT more usable over a larger set of problems, with computational cost advantages to be evaluated on a case-by-case basis.
With an appropriate selection of either the enumerative or MIP strategies based on the problem characteristics, the graph-based OED problem we tackle in this work could be used to directly plan a sensor path, or to provide a high-quality initial guess for control-based OED trajectory planning, thereby reducing the risk of getting trapped in local minima in the nonconvex design space.

\bmhead{Acknowledgements}
This work was supported by the Applied Mathematics activity within the U.S. Department of Energy, Office of Science, Advanced Scientific Computing Research, under Contract DE-AC02-06CH11357. 
We gratefully acknowledge the computing resources provided on Improv and Bebop,  high-performance computing clusters operated by the Laboratory Computing Resource Center at Argonne National Laboratory.

\bibliography{paperRefs}% common bib file

\appendix
\crefalias{section}{appendix}
\crefalias{subsection}{subappendix}
\section{Noise model: the 1D finite element approach}
\label{appx:1D-mesh_noise}

We wish to find a finite-dimensional representation of the operator $\mathcal{C}$ (or, more importantly, its inverse). To begin, we integrate the differential equation against a test function $\psi \in H_0^1((0,T))$ and apply integration by parts to obtain the weak form of \eqref{pde1D}, as follows:
\begin{equation}\label{weak}
\int_0^T v' \psi' \, dt
+ k^{-1} \int_0^T v \psi \, dt
=
\int_0^T f \psi
\qquad
\forall \psi \in H_0^1((0,T)).
\end{equation}
Defining $\mathcal{C}^{-1/2} = \frac{d}{dt} + k^{-1/2} \text{id}$, we may write this as
\begin{equation}\label{weakPDE}
(\mathcal{C}^{-1/2}v, \mathcal{C}^{-1/2}\psi )_{[0,T]} 
=
(f,\psi)_{[0,T]},
\qquad
\forall \psi \in H_0^1((0,T)),
\end{equation}
where $(\cdot, \cdot)_{[0,T]}$ indicates the $L^2$-inner product on $(0,T)$ used in \eqref{weak}.

At this stage, we perform a \textit{Galerkin projection} of our system. Namely, we restrict our solution $v$ and test functions $\psi$ to a finite-dimensional subspace $V \subset H^1_0((0,T))$ of dimension $N$ and let $\{\psi_1,\psi_2,\dots,\psi_N\}$ be a basis for $V$. Finally, we let $\mathcal{C}^{-1}_h$ be the finite-dimensional differential operator replacing $\mathcal{C}$ in $V$. Then the Galerkin approximation to $v$ is the solution $v_h \in V$ that solves 
\begin{equation}
    \psi_i^T \mathcal{C}_h^{-1/2 , T} \mathcal{C}_h^{-1/2} v_h = \psi_i^{T} w
\end{equation}
for each $\psi_i \in \{\psi_1,\psi_2,\dots,\psi_N\}$. 

We may thus take $C_{\text{noise}}^{-1}$ to be the matrix that contains the action of $\mathcal{C}_h^{-T/2} \mathcal{C}_h^{-1/2}$ on $v_h$ over all basis functions. We do this using the finite element method in 1D with linear Lagrange elements. 

\begin{center}
\begin{tikzpicture}[scale=1.1]
  \draw (0,0) -- (8,0);
  \foreach \x/\lab in {0/{$t_0=0$},1/{$t_1$},2/{$t_2$},3/{$t_3$},6/{$t_{n_t-1}$},8/{$t_{n_t}=T$}} {
    \draw (\x,0.1) -- (\x,-0.1);
    \node[below] at (\x,-0.1) {\lab};
  }
  \node at (4.5,0) {$\cdots$};
\end{tikzpicture}
\end{center}

Each ``element'' $[t_i,t_{i+1}]$ can be thought of as the $i$th
path increment. For example, the path below

\begin{center}
\begin{tikzpicture}[scale=0.9]
  \draw[thick]
    (0,0) node[below] {$t_0=0$}
    -- (1,1) node[above] {$t_1$}
    -- (2,1) node[above] {$t_2$}
    -- (3,0.5) node[right] {$t_3$}
    -- (4,1) node[above] {$t_4$}
    -- (5,0) node[below] {$t_5$}
    -- (6,0) node[below] {$t_6$}
    -- (7,1) node[above] {$t_{n_t}=T$};
\end{tikzpicture}
\end{center}

becomes our ``mesh'' when laid out flat.

Let $t_{i+1} - t_i = h_i$, the length of the $i$th increment (element).

Consider the three elements that touch nodes $i$ and $i+1$:

\begin{center}
\begin{tikzpicture}[scale=1.2]
  \draw (0,0) -- (6,0);
  \foreach \x/\lab in {0/{$t_{i-1}$},2/{$t_i$},4/{$t_{i+1}$},6/{$t_{i+2}$}} {
    \draw (\x,0.1)--(\x,-0.1);
    \node[below] at (\x,-0.1) {\lab};
  }
  \draw[red,thick] (0,0)--(2,0)--(4,0);
  \draw[red,thick] (2,0)--(4,0)--(6,0);
\end{tikzpicture}
\end{center}

Each element has two basis functions:
$\varphi_k^0$, $\varphi_k^1$ \quad (linear elements)
\[
\varphi_k^0
=
\frac{t - t_k}{t_{k+1}-t_k}
=
\frac{t - t_k}{h_k}
\]
\[
\varphi_k^1
=
\frac{t_{k+1} - t}{t_{k+1}-t_k}
=
\frac{t_{k+1} - t}{h_k}
\]

We split $C_{\text{noise}}^{-1}$ into two matrices:
\[
C_1^{-1} + C_2^{-1} = C_{\text{noise}}^{-1}
\]

On the $i$th element, we have the local problem:
\[
\left(
C_{1(i)}^{-1} + C_{2(i)}^{-1}
\right)
\begin{bmatrix}
v_i \\ v_{i+1}
\end{bmatrix}
= \vec{f}
\]
where
\[
C_{1(i)}^{-1}
=
\begin{bmatrix}
\int_{t_i}^{t_{i+1}} \left(\frac{d\varphi_i^0}{dt}\right)^2
&
\int_{t_i}^{t_{i+1}} \frac{d\varphi_i^0}{dt}\frac{d\varphi_i^1}{dt}
\\[6pt]
\int_{t_i}^{t_{i+1}} \frac{d\varphi_i^0}{dt}\frac{d\varphi_i^1}{dt}
&
\int_{t_i}^{t_{i+1}} \left(\frac{d\varphi_i^1}{dt}\right)^2
\end{bmatrix}
\]
which becomes:
\[
C_{1(i)}^{-1}
=
\frac{1}{h_i}
\begin{bmatrix}
1 & -1 \\
-1 & 1
\end{bmatrix}
\]

Additionally,
\[
C_{2(i)}^{-1}
=
\begin{bmatrix}
k^{-1}\!\!\int_{t_i}^{t_{i+1}} (\varphi_i^0)^2
&
k^{-1}\!\!\int_{t_i}^{t_{i+1}} \varphi_i^0 \varphi_i^1
\\[6pt]
k^{-1}\!\!\int_{t_i}^{t_{i+1}} \varphi_i^0 \varphi_i^1
&
k^{-1}\!\!\int_{t_i}^{t_{i+1}} (\varphi_i^1)^2
\end{bmatrix}
\]

This gives:
\[
C_{2(i)}^{-1}
=
\frac{h_i}{k}
\begin{bmatrix}
\frac{1}{3} & \frac{1}{6} \\
\frac{1}{6} & \frac{1}{3}
\end{bmatrix}
\]

To construct the global matrix, we note that the endpoints each belong to only one element. All other nodes touch two elements
(their contributions are summed along the diagonal). 

Thus, we have:
\[
C_1^{-1}
=
\begin{bmatrix}
h_0^{-1} & -h_0^{-1} & 0 & \cdots \\
-h_0^{-1} & h_0^{-1}+h_1^{-1} & -h_1^{-1} & \cdots \\
0 & -h_1^{-1} & h_1^{-1}+h_2^{-1} & \cdots \\
\vdots & \vdots & \vdots & \ddots
\end{bmatrix}
\]
or, entrywise:
\[
(C_1^{-1})_{00} = h_0^{-1},
\quad
(C_1^{-1})_{01} = -h_0^{-1}
\]
\[
(C_1^{-1})_{n_t(n_t-1)} = -h_{n_t-1}^{-1},
\quad
(C_1^{-1})_{n_t n_t} = h_{n_t-1}^{-1}
\]

For $i = 1,\ldots,n_t-1$:
\[
(C_1^{-1})_{i(i-1)} = -h_{i-1}^{-1}
\]
\[
(C_1^{-1})_{ii} = h_{i-1}^{-1} + h_i^{-1}
\]
\[
(C_1^{-1})_{i(i+1)} = -h_i^{-1}
\]

All other entries are zero.

Similarly,
\[
C_2^{-1}
=
\frac{1}{6k}
\begin{bmatrix}
2h_0 & h_0 & 0 & \cdots \\
h_0 & 2(h_0+h_1) & h_1 & \cdots \\
0 & h_1 & 2(h_1+h_2) & \cdots \\
\vdots & \vdots & \vdots & \ddots
\end{bmatrix}
\]
\[
(C_2^{-1})_{00} = \frac{h_0}{3k},
\quad
(C_2^{-1})_{01} = \frac{h_0}{6k}
\]
\[
(C_2^{-1})_{n_t(n_t-1)} = \frac{h_{n_t-1}}{6k},
\quad
(C_2^{-1})_{n_t n_t} = \frac{h_{n_t-1}}{3k}
\]

For $i = 1,\ldots,n_t-2$:
\[
(C_2^{-1})_{i(i-1)} = \frac{h_{i-1}}{6k}
\]
\[
(C_2^{-1})_{ii} = \frac{h_{i-1}+h_i}{3k}
\]
\[
(C_2^{-1})_{i(i+1)} = \frac{h_i}{6k}
\]
Summing the two contributions gives
\[
C^{-1}
=
\begin{bmatrix}
h_0^{-1} & -h_0^{-1} & 0 & \cdots \\
-h_0^{-1} & h_0^{-1}+h_1^{-1} & -h_1^{-1} & \cdots \\
0 & -h_1^{-1} & h_1^{-1}+h_2^{-1} & \cdots \\
\vdots & \vdots & \vdots & \ddots
\end{bmatrix} +
\frac{1}{6k}
\begin{bmatrix}
2h_0 & h_0 & 0 & \cdots \\
h_0 & 2(h_0+h_1) & h_1 & \cdots \\
0 & h_1 & 2(h_1+h_2) & \cdots \\
\vdots & \vdots & \vdots & \ddots
\end{bmatrix}
\]

\section{Convexity Proofs}
\label{appx:covx_proofs}

We use the direct line-restriction method described in \cite{boyd2004convex}, subsection 3.1.5, to prove the convexity of the OED objective functions.

Consider the posterior precision matrix expressed as
\begin{equation}\label{eq:H_eq_SigmaInv}
   H(\mathbf{y})
    =
    \Sigma_{\mathrm{pr}}^{-1}
    +
    \sum_{(i,j)\in\mathcal{E}} y_{ij}\mathbf{M}_{ij},
    \qquad
    H(\mathbf{y})
    =
    \Sigma_{\mathrm{post}}^{-1}(\mathbf{y}),
\end{equation}
where $\Sigma_{\mathrm{pr}}^{-1}\succ0$ and $\mathbf{M}_{ij}\succeq0$. 

Let $\mathbf{y}^{(a)}$ and $\mathbf{y}^{(b)}$ be two arbitrary paths in the relaxed design domain. A line segment joining the two paths can be defined as:
\begin{equation}
   \mathbf{y}(\theta) = (1-\theta)\mathbf{y}^{(a)} + \theta\mathbf{y}^{(b)}, \quad 0 \leq \theta \leq 1.
\end{equation}

Defining the posterior precision matrices for each relaxed path as:
\begin{equation}
   {H}_a \coloneqq {H}(\mathbf{y}^{(a)}), \quad {H}_b \coloneqq {H}(\mathbf{y}^{(b)}),
\end{equation}
the variation in the precision matrix is given by:
\begin{equation}
   \Delta {H} \coloneqq {H}_b - {H}_a = \sum_{(i,j)\in\mathcal{E}} \left(y_{ij}^{(b)}-y_{ij}^{(a)}\right){M}_{i,j},
\end{equation}

Hence, ${H}(\mathbf{y})$ can be restricted to the line $\mathbf{y}(\theta)$ as follows:
\begin{equation}\label{eq:Hytheta_is_Ha_plus_theta_DeltaH}
    {H}(\mathbf{y}(\theta))
    =
    \Sigma_{\mathrm{pr}}^{-1}
    +
    \sum_{(i,j)\in\mathcal{E}} y_{ij}(\theta){M}_{i,j}
    = (1-\theta){H}_a + \theta{H}_b = {H}_a + \theta\Delta{H}.
\end{equation}

Since ${H}_a \succ 0$ and ${H}_b \succ 0$, 
\begin{equation}
    {H}_a + \theta\Delta{H} \succ 0, \quad 0\leq\theta\leq1.
\end{equation}

\subsection{Log-D-optimality}
For a path $\mathbf{y}(\theta)$, $\theta \in [0,1]$, in the relaxed design domain, as defined above, the reduced log-D criterion
restricted to $\theta$ for arbitrary but fixed $\mathbf{y}^a$,
$\mathbf{y}^b$ reads:
\begin{equation}
    \psi_{\log D}(\theta) \coloneqq \Psi_{\log D}\left(\mathbf{y}(\theta)\right)
    \underset{\mathclap{\eqref{eq:H_eq_SigmaInv}}}
    =
    \log\det\left(H(\mathbf{y}(\theta))^{-1}\right)
    \underset{\mathclap{\eqref{eq:Hytheta_is_Ha_plus_theta_DeltaH}}}=
    -\log\det\left({H}_a + \theta\Delta{H}\right).
\end{equation}
The convexity of $\Psi_{\log D}$ follows if we can show that $\psi_{\log D}$ is convex.

To this end, we consider the normalized direction matrix
$C \coloneqq {H}_a^{-\frac{1}{2}}\Delta{H}{H}_a^{-\frac{1}{2}}$ and obtain by means of determinant
factorization:
\begin{equation}
     \det\left({H}_a + \theta\Delta{H}\right) = \det\left({H}_a^{\frac{1}{2}}\right)\det(I + \theta C )\det({H}_a^{\frac{1}{2}})
\end{equation}
Since $C$ is symmetric, it admits the eigendecomposition $C = Q\Lambda Q^{\top}$,
where $Q^{\top}Q = I$ and $\Lambda = \text{diag}(\lambda_1,\ldots,\lambda_M)$. 
Hence,
\begin{equation}\label{eq:det_Ha_plus_theta_DeltaH_representation}
     \det\left({H}_a + \theta\Delta{H}\right) =\det\left({H}_a\right)\det\left(I + \theta Q\Lambda Q^{\top}\right)
     =
     \det({H}_a) \det(I+\theta\Lambda)
     =
     \det(H_a) \prod_{k=1}^M(1+\theta\lambda_k).
\end{equation}
Since $\det(H_a) \succ 0$ and $H_a + \theta \Delta H 
\succ 0$, \eqref{eq:det_Ha_plus_theta_DeltaH_representation} implies
that $\prod_{k=1}^M(1+\theta\lambda_k)$ must consist
of factors that are strictly positive for all
$\theta \in [0,1]$ and pairs of factors that are
both strictly negative
for all $\theta$. No sign change of any
factor can occur since $\det (H_a + \theta H) > 0$
for all $\theta \in [0,1]$. Thus, we can write
\begin{equation}\label{eq:psi_decomposition}
    \psi_{\log D}(\theta)
= -\log\det (H_a)
+ \sum_{k: \lambda_k > -1} -\log (1 + \theta \lambda_k)
+ \sum_{(i,j) \in I} -\log\big( (1+ \theta \lambda_i) (1 + \theta \lambda_j)\big),
\end{equation}
where $I$ is a set of index pairs that together
make up the indices of the factors that are strictly 
negative for all $\theta$, that is, where $\lambda_k < -2$.
The first term in \eqref{eq:psi_decomposition} is
constant, the terms in the first
sum are convex since $-\log$ is convex, and the
terms in the third addend are convex as the composition
of an inner convex function with an outer convex, nondecreasing function. Consequently, $\psi_D$ is
convex in $[0,1]$ as the sum of convex functions.

\subsection{A-optimality}
For a path $\mathbf{y}(\theta)$, $\theta \in [0,1]$, in the relaxed design domain, as defined above, the reduced A-criterion
restricted to $\theta$ for arbitrary but fixed $\mathbf{y}^a$,
$\mathbf{y}^b$ reads:
\begin{equation}
\psi_{A}(\theta)
= \Psi_{A}\left(\mathbf{y}(\theta)\right)
\underset{\mathclap{\eqref{eq:H_eq_SigmaInv}}}= \operatorname{Tr}\big(H(\mathbf{y}(\theta))^{-1}\big)
\underset{\mathclap{\eqref{eq:Hytheta_is_Ha_plus_theta_DeltaH}}}= \operatorname{Tr}\big(({H}_a + \theta\Delta{H})^{-1}\big)
\end{equation}
The convexity of $\Psi_{A}$ follows if we can show that $\psi_{A}$ is convex.

As for $\psi_{\log D}$, we consider $C \coloneqq {H}_a^{-\frac{1}{2}}\Delta{H}{H}_a^{-\frac{1}{2}}$
with eigendecomposition $C = Q\Lambda Q^\top$, where $Q^\top Q = I$, and $\lambda = \operatorname{diag}(\lambda_1,\ldots,\lambda_M)$.
We then obtain by trace calculus
\begin{equation}
\operatorname{Tr}\big(({H}_a + \theta\Delta{H})^{-1}\big)
= \operatorname{Tr}\big({H}_a^{-1}\left(I + \theta C\big)^{-1}\right)
= \operatorname{Tr}\big(Q^{\top}{H}_a^{-1}Q(I+\theta\Lambda)^{-1}\big).
\end{equation}
We define $W \coloneqq Q^{\top}H_a^{-1}Q$. Inserting $W$ into the right-hand side above yields
\[
\operatorname{Tr}\big(({H}_a + \theta\Delta{H})^{-1}\big)
=
\operatorname{Tr}\big(W(I+\theta\Lambda)^{-1}\big) = \sum_{k=1}^M W_{kk} (1 + \theta \lambda_k)^{-1}
\]
We have $W \succ 0$ since $H_a^{-1} \succ 0$ and $Q$ is orthogonal. Consequently, $W_{kk} > 0$
for all $k \in \{1,\ldots,M\}$.
Since $\psi_A(\theta) > 0$ for all $\theta \in [0,1]$, we have $\lambda_k > -1$ for all $k \in \{1,\ldots,M\}$
and since $x \mapsto 1/(1 + \theta x)$ is convex in $(-1/\theta,\infty)$, we obtain that $\psi_A$ is convex
in $[0,1]$ as the sum of convex functions.

\subsection{Numerical analysis of the convexity behavior of ME-optimality}
\label{appx_sub:MEopt_nonconv}

This subsection investigates how the convexity behavior of the ME-optimality criterion varies with the parameter dimension \(M\). The criterion is defined as the spectral condition number of the posterior precision matrix,
\[
\Psi_{\mathrm{ME}}(\mathbf y)
=
\kappa_2\!\left(H(\mathbf y)\right)
=
\frac{\lambda_{\max}\!\left(H(\mathbf y)\right)}
     {\lambda_{\min}\!\left(H(\mathbf y)\right)},
\]
which is equal to the condition number of the posterior covariance matrix. Although ME-optimality is generally not convex in the relaxed path variables, the numerical results indicate that its behavior becomes increasingly convex-like as the number of inferred parameters increases.

For each parameter dimension $
M\in\{2,3,5,10,20,50,100\},
$ \(20{,}000\) pairs of relaxed paths were randomly generated. Let
\(\mathbf M^{(a)}\) and \(\mathbf M^{(b)}\) denote the total Fisher information matrices associated with two paths, with the interpolation parameter denoted by \(\theta\in[0,1]\). The posterior precision matrix along the line segment between the two path designs is
\[
H(\theta)
=
\Sigma_{\mathrm{pr}}^{-1}
+
\theta\mathbf M^{(a)}
+
(1-\theta)\mathbf M^{(b)}.
\]

For each path pair, the ME objective was evaluated over a discretization of \(\theta\in[0,1]\), and the convexity condition
\[
\Psi_{\mathrm{ME}}\!\left(H(\theta)\right)
\le
\theta\Psi_{\mathrm{ME}}\!\left(H^{(a)}\right)
+
(1-\theta)\Psi_{\mathrm{ME}}\!\left(H^{(b)}\right),
\]
was tested with a prescribed numerical tolerance. A path pair was classified as a convexity violation if the inequality failed for at least one value of \(\theta\). In addition, the relative variation of the smallest eigenvalue along each interpolation was computed as
\[
r_{\min}
=
\frac{
\displaystyle
\max_{\theta\in[0,1]}
\lambda_{\min}\!\left(H(\theta)\right)
-
\min_{\theta\in[0,1]}
\lambda_{\min}\!\left(H(\theta)\right)
}{
\displaystyle
\operatorname{mean}_{\theta\in[0,1]}
\lambda_{\min}\!\left(H(\theta)\right)
}.
\]

\begin{figure}[H] 
     \centering
\includegraphics[angle=0,scale=0.65]{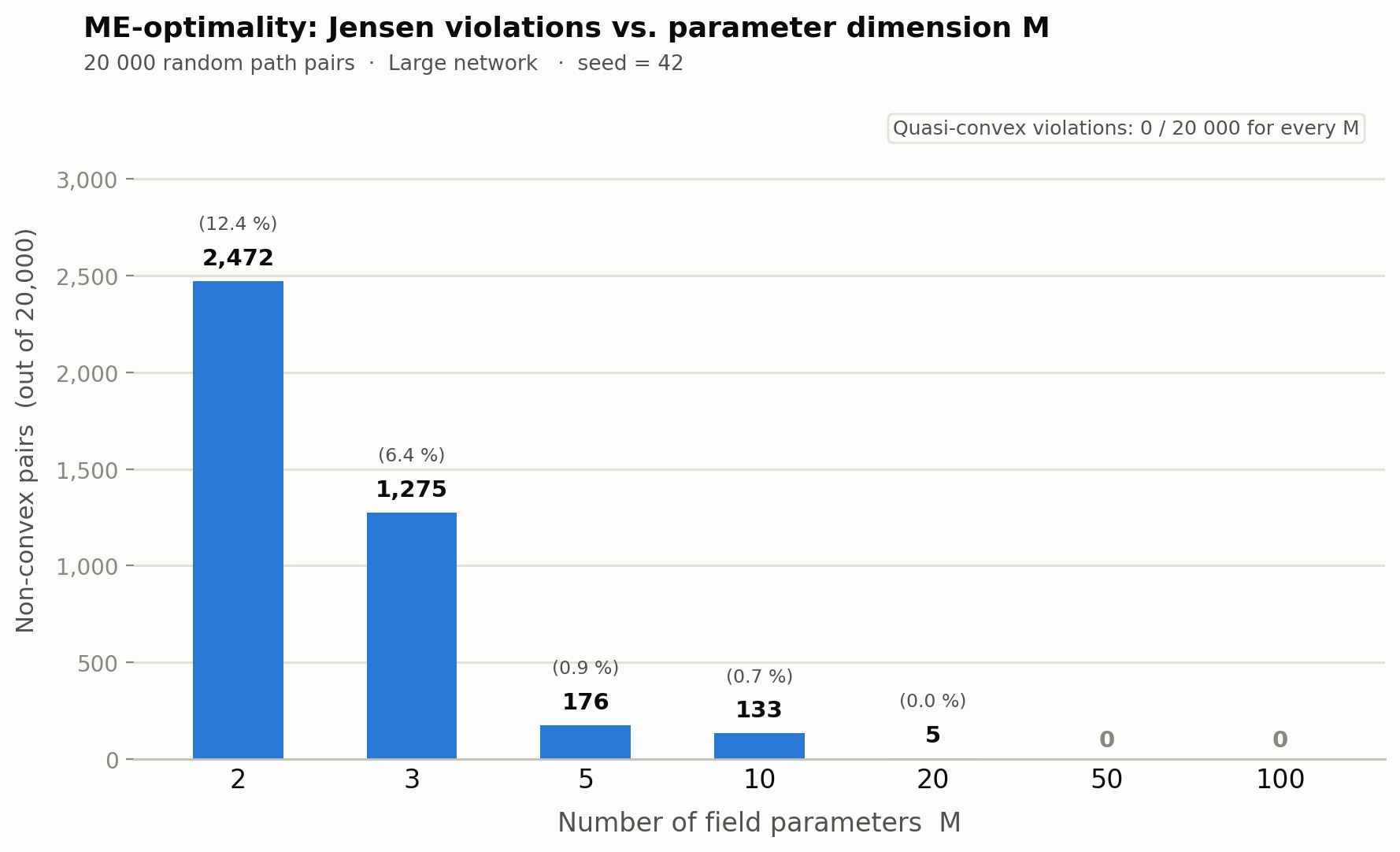}
\caption{Numerical convexity analysis for ME-optimality: Jensen's inequality violations vs. parameter dimension $M$.}
     \label{fig:ME_optimality}
\end{figure}

\begin{figure}[H] 
    \centering
\includegraphics[angle=0,scale=0.65]{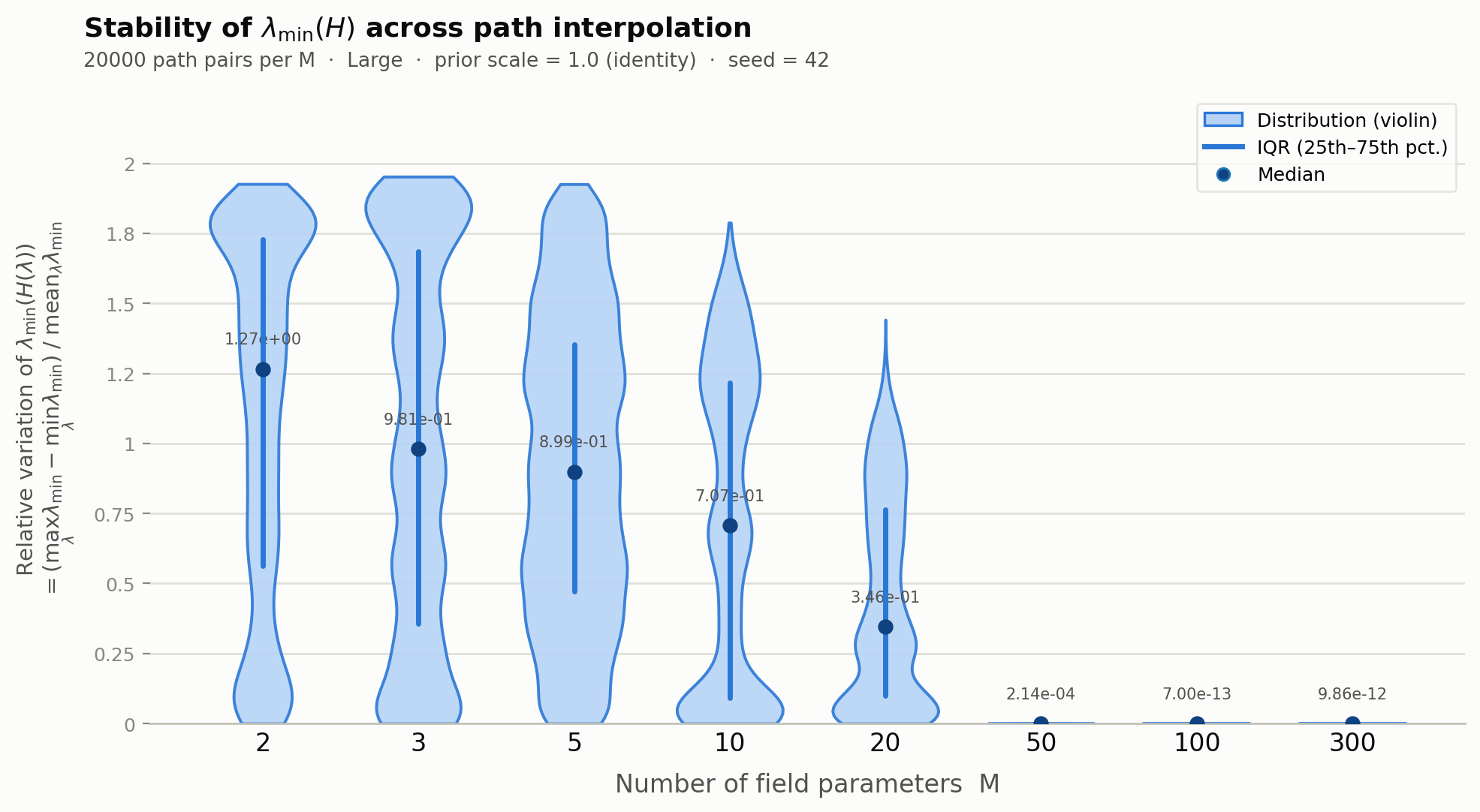}
\caption{Variation of $\lambda_{min}(H)$ across random paths for different numbers of field parameters.}
     \label{fig:ME_optimality_hourglass}
\end{figure}

As shown in Fig. \ref{fig:ME_optimality}, the number of Jensen-inequality violations decreased substantially with increasing \(M\). Among the \(20{,}000\) path pairs, \(2{,}472\) violations were observed for \(M=2\), \(1{,}275\) for \(M=3\), \(176\) for \(M=5\), \(133\) for \(M=10\), and only \(5\) for \(M=20\). No violations were observed for \(M=50\) or \(M=100\). This reduction was accompanied by a marked decrease in the relative variation of \(\lambda_{\min}(H(\theta))\), indicating that the smallest eigenvalue becomes nearly invariant across different path interpolations at larger parameter dimensions (Fig. \ref{fig:ME_optimality_hourglass}).

This stabilization provides a possible explanation for the observed convex-like behavior. If the smallest eigenvalue is approximately constant over the design domain,
\[
\lambda_{\min}\!\left(H(\mathbf y)\right)\approx c>0,
\]
then the ME criterion would reduce to
\[
\Psi_{\mathrm{ME}}(\mathbf y)
\approx
\frac{1}{c}
\lambda_{\max}\!\left(H(\mathbf y)\right).
\]

Since \(H(\mathbf y)\) is affine in \(\mathbf y\) and the maximum eigenvalue of an affine symmetric matrix is convex, this limiting form would be convex for the minimization of $\Psi_{\mathrm{ME}}(\mathbf y)$. In the present experiments, the increase in the number of inferred parameters indicates that the objective increasingly resembles a scaled maximum-eigenvalue criterion over the sampled region of the design space.

The quasiconvexity condition
\[
\Psi_{\mathrm{ME}}\!\left(H(\theta)\right)
\le
\max\left\{
\Psi_{\mathrm{ME}}\!\left(H^{(a)}\right),
\Psi_{\mathrm{ME}}\!\left(H^{(b)}\right)
\right\}
\]
was also evaluated, and no violations were observed for any tested parameter dimension.

\clearpage

\section{Analytical gradients}

\subsection{(Log-)D-optimality}
\label{appx:Dopt_gradients}

We recall that $\Psi_{\log D}$ reads
\begin{gather}
    \Psi_{\log D}(\mathbf{y})
    =
    \log \Psi_D(\mathbf{y})
    =
\log\det\left(\Sigma_{\mathrm{post}}(\mathbf{y})\right)
    =
    -\log\det\left(H(\mathbf{y})\right).
\end{gather}
for $\mathbf{y}\in[0,1]^{|\mathcal{E}|}$ and with 
$H(\mathbf{y})
    =
    \Sigma_{\mathrm{pr}}^{-1}
    +
    \sum_{\{i,j\}\in\mathcal{E}} y_{ij}\mathbf{M}_{ij}$;
    see \eqref{eq:H_eq_SigmaInv}.
For a fixed edge $\{i,j\} \in \mathcal{E}$, the inverse derivative identity
yields
\begin{equation}\label{eq:sigma_post_derivative}
      \frac{\partial \Sigma_{\mathrm{post}}}{\partial y_{ij}}(\mathbf{y})
    =
    -
    \Sigma_{\mathrm{post}}(\mathbf{y})
    \mathbf{M}_{ij}
    \Sigma_{\mathrm{post}}(\mathbf{y}).
\end{equation}
Using Jacobi's formula, we compute the D-optimality gradient:
\begin{equation}
    \textcolor{black}{ \frac{\partial \Psi_D}{\partial y_{ij}}
    = \det\left( \Sigma_{\mathrm{post}}(\mathbf{y})\right) \operatorname{Tr}\left( \Sigma_{\mathrm{post}}^{-1}(\mathbf{y}) \frac{\partial \Sigma_{\mathrm{post}}}{\partial y_{ij}}(\mathbf{y})\right)}
    =
    -\det\left(\Sigma_{\mathrm{post}}(\mathbf{y})\right) \operatorname{Tr}\left(\mathbf{M}_{ij}
    \Sigma_{\mathrm{post}}(\mathbf{y})\right).
\end{equation}
Using the chain rule, we deduce that the partial derivative of the log-D-optimality criterion
is
\begin{equation}
 \frac{\partial \Psi_{\log D}}{\partial y_{ij}}(\mathbf{y})
    = \frac{1}{\mathrm{det}(\Sigma_{\mathrm{post}}(\mathbf{y}))}\frac{\partial \Psi_D}{\partial y_{ij}}(\mathbf{y}) = -
    \operatorname{Tr}
    \left(
        \mathbf{M}_{ij}
        \Sigma_{\mathrm{post}}(\mathbf{y})
    \right).
\end{equation}

\subsection{A-optimality}
\label{appx:Aopt_gradients}
We recall that $\Psi_A$ reads
\begin{gather}
    \Psi_{A}\left(\mathbf{y}(\theta)\right)
= \operatorname{Tr}\big(\Sigma_{\mathrm{post}}(\mathbf{y})\big)
\end{gather}
so that we obtain from
\eqref{eq:sigma_post_derivative}
that
\begin{gather}
    \frac{\partial\Psi_{A}}{\partial_{ij}}\left(\mathbf{y}(\theta)\right)
= -\operatorname{Tr}\big(
\Sigma_{\mathrm{post}}
\mathbf{M}_{ij}
\Sigma_{\mathrm{post}}
\big)
\end{gather}
for $\mathbf{y} \in [0,1]^{|\mathcal{E}|}$ and $\{i,j\} \in \mathcal{E}$.

\clearpage
\section{Advection field}
\label{appx:advection_field}

\begin{figure}[!htbp]
\centering
% \hspace*{-2cm}
% trim={left bottom right top}
%trim={2.5cm 5cm 8.5cm 5cm},clip,
\includegraphics[trim={1cm 0.8cm 2.2cm 0.5cm},clip,width=0.55\textwidth]{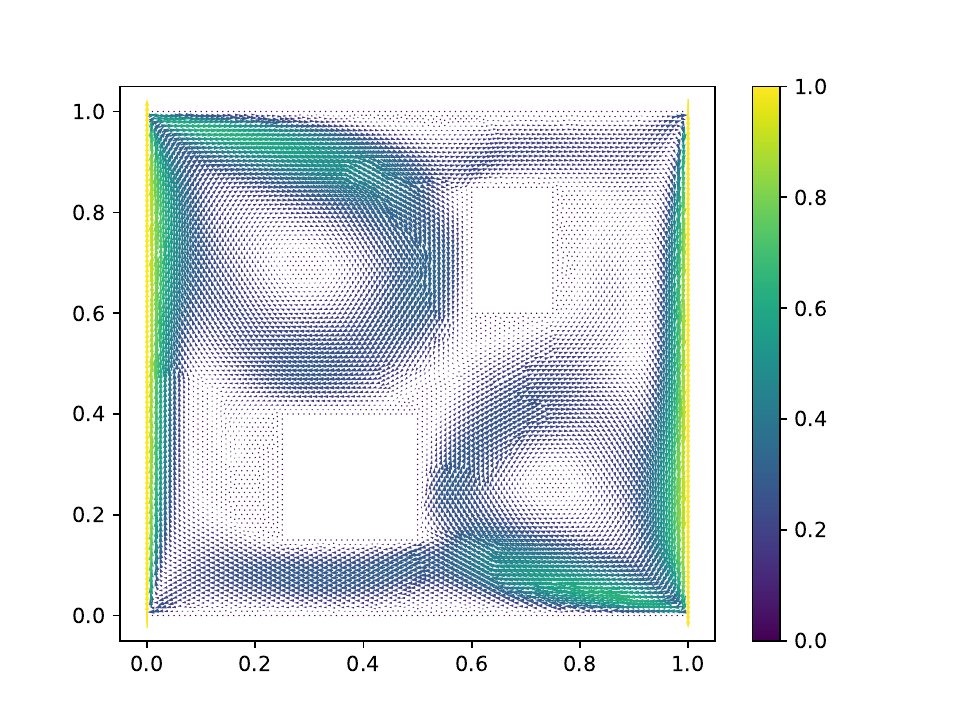}
\caption{Plot of the advection field from \Cref{eq:advection}.}
\label{fig:adfield_PDE}
\end{figure}

The advection field used in the advection-diffusion equation~\eqref{eq:advection-diffusion}, namely the wind velocity field, is given by the solution to the stationary Navier--Stokes equation with viscosity $\nu = 1/500$:
\begin{equation}
\begin{cases}
    (\mathbf{v} \cdot \nabla)\mathbf{v} - \nu \Delta \mathbf{v} + \nabla p = 0, &\rm{ in } \ \Omega \\
      \quad \quad \ \ \ \quad \quad \quad \quad \nabla \cdot \mathbf{v} = 0, &\rm{ in } \ \Omega \\
   \qquad \qquad \qquad \qquad \ \ \mathbf{v} = [0,0]^T, & \rm{ on } \ \partial \Omega \ \setminus \{x=0,1\} \\
    \qquad \qquad \qquad \qquad \ \ \mathbf{v} = [0,1]^T, & \rm{ on } \ \{x =0\} \nonumber \\
     \qquad \qquad \qquad \qquad \ \ \mathbf{v} = [0,-1]^T, & \rm{ on } \ \{x =1\}. 
     \end{cases}
    \label{eq:advection}
\end{equation}
The Navier--Stokes system is solved using the iterated penalty method (see, e.g., \cite{brenner2008mathematical}) with fourth-degree Lagrange finite elements for the velocity $\mathbf{v}$. The iterations are run until $\|\nabla \cdot \mathbf{v}\|_{L^2(\Omega)} \leq 10^{-11}$, and the iterative penalty constant is $10^6$. The mesh is a barycentric refinement of the mesh used for the advection-diffusion problem. The solution field for $\mathbf{v}$ is shown in \Cref{fig:adfield_PDE}.

\end{document}